\documentclass[10pt,a4paper]{article}
\usepackage[T1]{fontenc}
\usepackage{graphicx}
\usepackage{mathtools}
\usepackage{amssymb}
\usepackage{amsthm}
\usepackage{dsfont}
\usepackage{amsmath}
\usepackage{thmtools}
\usepackage{xcolor}
\usepackage{nameref}
\usepackage{babel}
\usepackage{cleveref}
\usepackage[authoryear,round]{natbib}
\usepackage{dsfont}
\usepackage{ifthen}
\usepackage{pgfplots}
\pgfplotsset{compat=1.18}
\usepackage{subcaption}
\definecolor{rgbblue}{RGB}{68,119,170}
\definecolor{rgbgreen}{RGB}{34,136,51}
\definecolor{rgbviolet}{RGB}{170,51,119}

\newboolean{toggleappendix}
\newcommand{\storeproof}[2]{
  \ifthenelse{\boolean{toggleappendix}}%
    {\expandafter\gdef\csname proof-#1\endcsname{#2}}%
    {\begin{proof}#2\end{proof}}
}

\newcommand{\showproof}[1]{%
  \ifthenelse{\boolean{toggleappendix}}%
    {\begin{proof}\csname proof-#1\endcsname\end{proof}}%
    {}
}

\usepackage[left=2.5cm, right=2.5cm, top=2.5cm, bottom=2.5cm]{geometry}

\newtheorem{theorem}{Theorem}
\numberwithin{theorem}{section}
\newtheorem{lemma}[theorem]{Lemma}

\newtheorem{proposition}[theorem]{Proposition}

\newtheorem{definition}[theorem]{Definition}
\theoremstyle{remark}

\renewcommand{\i}{\mathrm{i}}
\newcommand{\R}{\mathbb R}
\newcommand{\E}{\mathbb E}
\renewcommand{\d}{\;\mathrm{d}}
\DeclareMathOperator{\FS}{FS}
\renewcommand{\hat}{\widehat}

\allowdisplaybreaks

\usepackage{todonotes}

\title{Minimax theory for distributional regression under a general class of multivariate scoring rules }

\author{Lea Kunkel, Mathias Trabs and Tilmann Gneiting}
\date{Ruhr University Bochum, Heidelberg University and \\ Heidelberg Institute for Theoretical Studies}

\begin{document}
	\maketitle
	\begin{center}
	\begin{minipage}{0.8\textwidth}

Distribution regression estimators are a basic building block in the construction of probabilistic forecasts. We investigate their evaluation via the Fourier scores, a family of strictly proper scoring rules that generalize the energy score. We elucidate the links between proper scoring rules and the risk-minimization framework that is standard in statistical learning theory, and we derive representations of the Fourier scores that facilitate sampling beyond the energy regime. This extension reveals structural properties and clarifies connections to other distribution divergences. We then prove minimax rates of convergence for conditional distribution estimation in multivariate i.i.d.~settings. The analysis establishes that conditional distribution estimation under the energy score is only as hard as the mean regression task, whereas the newly established Fourier scores allow for a regime that is sensitive to the properties of conditional densities. 
\end{minipage}
\end{center}

\section{Introduction}

Predicting a probability distribution rather than a single value takes account of the uncertainty in forecasting and, therefore, has been advocated as the preferable way of prediction \citep{Dawid1984, Gneiting_Katzfuss2014}.  Forecasts in the form of probability distributions have become omnipresent in a variety of application areas, particularly when crucial decisions depend on risk evaluation.  Prominent examples include weather and climate prediction \citep{Palmer2002, Collins2007-eg, Price2025-oe} and forecasts of natural hazards \citep{Pappenberger2011, Schorlemmer2018}.  In banking regulation and actuarial applications, functionals of predictive distributions, such as value-at-risk or expected shortfall, play central role \citep{Artzner1999, foellmer2011}.  In all these settings, forecasts build on covariate information, thereby yielding a distributional regression setting, where forecasting and estimation problems are intimately connected \citep{Klein2024}.

\subsection{Assessing forecast and estimation quality}

An immediate question is for the assessment of the quality of distributional regression estimators. In forecasting, a well established method is to use a proper scoring rule, with the continuous ranked probability score (CRPS) and the energy score being prominent examples.  A proper scoring rule quantifies the deviation between a distributional forecast and a realization, subject to the  requirement that the true distribution achieves the best possible expected score \citep{gneitingRaftery2007}.  In mathematical statistics, a seemingly different approach has been taken: The distributional estimator is compared to a presumed true distribution and evaluated via worst-case error bounds in terms of discrepancies, such as the total variation distance, the Kullback-Leibler discrepancy, or the $L^2$-distance of the respective densities.  Of particular recent interest are Wasserstein distances due to their ability to capture geometric properties \citep{Panaretos2019}.
The two approaches are naturally linked, since any proper scoring rule induces a divergence measure \citep{gneitingRaftery2007} with desirable properties when used as a distance or discrepancy between probability measures \citep{Thorarinsdottir2013}.
This distance or discrepancy can then be used to derive rates of convergence: \cite{Chen2026} evaluate neural network based distributional regression estimators in an energy score framework for compositional regression functions.

In the setting of distributional regression, one strives to provide unbiased risk estimates in terms of the chosen distance measure, based on a validation sample, which is fundamental for comparisons and parameter tuning. Scoring rules offer unbiased risk estimates straightforwardly. At the same time, the behaviour of the distance measure with respect to properties of the true distribution should be transparent. A well-established method for quantifying the difficulty of the estimation problem is to establish \emph{minimax rates of convergence}, which may depend on the distance measure at hand and the true distribution. Faster rates indicate a less challenging problem, perhaps corresponding to the use of a weaker distance measure, and slower rates indicate a harder problem.  Conversely, when compared between distinct distance measures, these rates may provide insights into their suitability for practical usage. 

While minimax rates of convergence have been studied intensively in terms of the total variation distance and Wasserstein distances \citep{Devroye1985-ln,niles_weed2022,li2022minimax}, asymptotic results in terms of divergence measures that are based on prominent proper scoring rules have only recently been obtained.  The obtained minimax rates of convergence depend on the dimension and the smoothness of the covariates and are limited to one-dimensional response variables \citep{pic2023, schmidt2024generative, Dombry2024, Dombry2025}. The key goal of our work is to extend these results to the multivariate setting and in terms of a flexible class of divergences that are associated to proper scoring rules.

\subsection{Main contributions: Asymptotic minimax theory in terms of the Fourier score}

Our starting point is the Fourier score \citep{gneitingRaftery2007}, which is a generalization of the popular energy score and, in contrast to the CRPS, is applicable in the multivariate case. As noted, any scoring rule is linked to a divergence measure, for details see Section~\ref{sec:proper_scoring_rules}. In case of the Fourier score, we obtain a negatively homogeneous Sobolev distance, which we will call the \textit{Fourier divergence}
\begin{equation}\label{def:fourier_norm}
d_{\FS,\gamma}(\mu,\nu) = \int \frac{|\varphi_{\mu}(u)-\varphi_{\nu}(u)|^2}{|u|^{\gamma}}\; \mathrm{d}u
\end{equation}
for probability measures $\mu$ and $\nu$ on $\mathbb R^d$ with characteristic functions $\varphi_\mu$ and $\varphi_\nu$, respectively. Interpreting a mean score as empirical risk with the score as loss function, the expected divergence measure is the underlying excess risk, which provides a clear link between forecasting and estimation.

For $\gamma \in (0,d+2)$ the Fourier divergence from \eqref{def:fourier_norm} yields a flexible family of distances ranging from the $L^2$-distance between densities in the limit case $\gamma =0$ to the energy score divergences for $\gamma \in (d,d+2)$. The Fourier divergence thus allows for a multifaceted evaluation of distributional estimators. 
We derive representations of the Fourier score that avoid the necessity of invoking characteristic functions. These representations generalize the energy score to negative powers and allow for easy-to-calculate unbiased risk estimates. 

We prove minimax optimal rates of convergence for conditional distribution estimation with respect to the Fourier divergence (up to a logarithmic factor). The optimal rate is achieved by the local polynomial conditional kernel density estimator of \cite{Fan1996}. The minimax rates show a phase transition at $\gamma=d$. Separating the regularity of the conditional distributions in the direction of the covariates from the regularity in the response variable, we observe anisotropic rates of convergence in the regime $\gamma<d$ with a non-trivial dependence on $\gamma$. In the special case $\gamma=0$ we recover the minimax rates obtained by \cite{Efromovich2007-mx}. In contrast, in the energy score regime $\gamma>d$ the rate of convergence for distributional regression is the same as the well known rate for mean regression, in line with the CRPS based analyses of \cite{pic2023} and \cite{schmidt2024generative}. Consequently, the widely-used energy scores show reduced sensitivity with respect to finer features of the population.

\subsection{Further related literature}

The study of distributional estimators is typically focused on a specific estimator and a specific choice of evaluation metric. A classical approach to model other characteristics than the mean is quantile regression \citep{Koenker1978-zm} and ramifications thereof, see for example \cite{chernozhukov2010quantile}. The work of \cite{Yu1998-nc} motivated \cite{hall1999}, who proposed an estimator very close to the Nadaraya-Watson (NW) kernel estimator, that we are going to introduce in \eqref{eq:NW_estimator_intro}. Asymptotic properties of the NW estimator have been studied by \cite{Hyndman1996-ku} with respect to the $L^2$ distance. \cite{Efromovich2007-mx} obtained anisotropic minimax rates for conditional density estimators in the $L^2$ distance. \cite{li2022minimax} studied minimax properties of a histogram-typed conditional density estimator in the total variation distance. The setting where for a given set of covariates several observations of the target are available has been investigated by \cite{Bott2017-ir}.  

In the literature on proper scoring rules for multivariate outcomes, their discrimination ability has been studied by \citet{pinson2013discrimination} and \citet{Alexander2022-wz}.  In the univariate case, \cite{Buchweitz2026} investigate their behaviour under scaling and shifting of the predictive distributions.  Another recent line of research introduces distributional regression estimators specifically as empirical risk minimizers with respect to proper scoring rules, such as isotonic distributional regression \citep{henzi2021isotonic} for univariate outcomes, and engression \citep{shen2025engression, shen2026generalized}, which applies in the multivariate case and leverages the energy score. 

\subsection{Organisation of the paper}

In Section~\ref{sec:proper_scoring_rules} we connect the classical concept of risk from statistical learning to proper scoring rules. We embed scoring rules resulting from \eqref{def:fourier_norm}, which particularly include a negative energy-type score, in the theory of proper scoring rules and subsequently investigate the relation to other divergence measures studied in mathematical statistics. In Section~\ref{sec:rates_fourier_score} we investigate minimax properties of the evaluation of distributional estimators in the Fourier divergence. We first derive a lower bound to assess our results. Subsequently we derive an anisotropic rate of convergence for a local polynomial estimator that matches the lower bound and is thus minimax optimal up to a logarithmic factor. All proofs are postponed to Section~\ref{sec_proofs_conditional}.

In its current form, our report documents and proves minimax rates of convergence for conditional distribution estimation. Follow-up work with numerical studies, their interpretation, and consequences for statistical inference is in preparation and will be available soon. 

\section{Scoring rules and associated discrepancies }
\label{sec:proper_scoring_rules}

Before we introduce the statistical problem let us collect some \emph{notation:} $|\cdot|$ denotes the Euclidean norm. For $f\in L^1(\mathcal X)$ we denote the Fourier transform as $\mathcal{F}f(u) \coloneqq \int e^{\mathrm{i}\langle x,  u \rangle}f(x)\; \mathrm{d}x$, where $\mathrm{i}$ denotes the imaginary unit. For $\ell \in \mathbb{N}$ and $\nu \in\{0, \ldots, \ell\}^{d_{\mathrm{x}}}$, we use the usual multi-index notation $\partial^\nu:=\prod_{j=1}^d \partial_j^{\nu_j}$, where $\partial_j$ denotes the partial derivative with respect to the $j$-th coordinate, $|\nu| = \nu_1+\cdots+\nu_{d_{\mathrm{x}}}, \nu!:=\nu_{1}!\ldots \nu_{d_{\mathrm{x}}}!$, and $x^\nu=\prod_{i=1}^{d_{\mathrm{x}}} x_i^{\nu_i}$. Particularly, we order the coordinates of any vector indexed in $\nu\in\{0, \ldots, \ell\}^{d_{\mathrm{x}}}$ lexicographically. 
\medskip 

Let $(X_1, Y_1), ..., (X_n, Y_n)$ be an i.i.d.~sample with unknown joint distribution $\mathbb{P}^*_{X,Y}$ on $\mathbb R^{d_{\mathrm{x}}}\times\mathbb R^{d_{\mathrm{y}}}$. The goal of distributional regression and probabilistic forecasting is to estimate the conditional distribution $\mathbb{P}^*_{Y|X=x}$ for $x \in \mathbb{R}^{d_{\mathrm{x}}}$. A \emph{proper scoring rule} is a measurable function $S\colon \mathcal{P} \times \mathcal{X} \rightarrow \overline{\mathbb{R}}$ such that
$$
\mathbb{E}_{X \sim \mu}[S(\mu, X)] \leq \mathbb{E}_{X \sim \mu}[S(\nu, X)] \text { for all } \mu, \nu \in \mathcal{P} ,
$$
where $\mathcal{P}$ is a convex set of probability distributions, and $S$ is called strictly proper if equality only holds true for $\mu=\nu$. We assume throughout that the true conditional distribution $\mathbb{P}_{Y|X=x}$ is a member of $\mathcal{P}$ for every $x\in \mathbb{R}^{d_{\mathrm{x}}}$. An arbitrary scoring rule $S$ can be associated to a divergence measure, which acts as a distance or discrepancy of probability measures:
\begin{equation}\label{def:divergence_fuction}
    \mathbb{E}_{Y \sim \nu}[S(\mu, Y)] = d(\mu, \nu) + c(\nu) \quad \text{with discrepancy} \quad  d(\mu, \nu)\coloneqq \mathbb{E}_{Y \sim \nu}[S(\mu, Y)] - \mathbb{E}_{Y \sim \nu}[S(\nu, Y)],
\end{equation}
where $c(\nu)= \mathbb{E}_{Y \sim \nu}[S(\nu, Y)]$ is the entropy function and does not depend on the forecast $\mu$.

For a given proper scoring rule $S$ the performance of a conditional distribution estimator $\hat{\mathbb{P}}_{Y|X}$ is evaluated using a test sample $(\bar{X}_{1},\bar{Y}_{1}),\dots,(\bar{X}_{m},\bar{Y}_{m})\sim\mathbb P^*_{X,Y}$ following the same distribution as the training sample through the empirical risk
\begin{equation}
R_{m}(\hat{\mathbb{P}}_{Y|X}):=\frac{1}{m}\sum_{j=1}^{m}S(\hat{\mathbb{P}}_{Y|X=\bar{X}_j},\bar{Y}_{j}).\label{eq:scoring_rule_evaluation}
\end{equation}
If $(\bar{X}_{1},\bar{Y}_{1}),\dots,(\bar{X}_{m},\bar{Y}_{m})\sim\mathbb P^*_{X,Y}$ follow the same distribution as the training sample, the population counterpart to the empirical risk $R_{m}(\hat{\mathbb{P}}_{Y|X})$ is given by
\begin{align}
	R(\hat{\mathbb{P}}_{Y|X}) & =\mathbb{E}_{(\bar{X}_{j},\bar{Y}_{j})}[R_{m}(\hat{\mathbb{P}}_{Y|X})]\label{eq:Risk} \\
	& =\mathbb{E}_{(\bar{X}_{1},\bar{Y}_{1})}\big[S(\hat{\mathbb{P}}_{Y|X=\bar{X}_1},\bar{Y}_{1})\big] \nonumber\\
	& = \mathbb{E}_{\bar{X}_1} \big[ \mathbb{E}_{\bar{Y}_1 |\bar{X}_1} \big[S(\hat{\mathbb{P}}_{Y|\bar{X}_1},\bar{Y}_{1})-S(\mathbb{P}^*_{Y|X=\bar{X}_1},\bar{Y}_{1})   \big]\big] + \mathbb{E}_{\bar{X}_1} \big[ \mathbb{E}_{\bar{Y}_1 |X=\bar{X}_1} \big[S(\mathbb{P}^*_{Y|\bar{X}_1},\bar{Y}_{1})   \big]\big] 
	 \nonumber\\
     &=\mathbb{E}_{X} \big[d(\hat{\mathbb P}_{Y|X},\mathbb P^*_{Y|X}) \big]+\mathbb E_X\big[c(\mathbb P^*_{Y|X})\big]\nonumber
\end{align}
with discrepancy $d$ and entropy function $c$ from \eqref{def:divergence_fuction}.

Since the entropy function does not depend on the estimator and the scoring rule is proper, the excess risk associated to the risk $R(\hat{\mathbb{P}}_{Y|X})$ is given by 
\begin{equation}\label{def:risk}
	\mathcal{E}(\hat{\mathbb{P}}_{Y|X}):=R(\hat{\mathbb{P}}_{Y|X})-\min_{\mathbb{P}_{Y|X=x}\in \mathcal{P}}R(\mathbb{P})= \mathbb{E}_{X} \big[ d(\hat{\mathbb P}_{Y|X},\mathbb P^*_{Y|X})\big]\ge 0.
\end{equation}
where the minimum is taken over all (measurable) maps $x\mapsto \mathbb P_{Y|X=x}\in \mathcal{P}$. In case of a strictly proper scoring rule, the minimal argument is unique. 

\medskip
A very widely used score in the one dimensional case is the \textit{continuous ranked probability score} (CRPS), defined as
\begin{equation*}
\operatorname{CRPS}(\mu, x)=\int(F(y)-\mathds{1}\{y \geq x\})^2 \mathrm{d} y = \mathbb{E}_{X \sim \mu}[|X-x|] -\frac{1}{2} \mathbb{E}_{X, X^{\prime} \overset{i.i.d}{\sim} \mu}[|X-X^{\prime}|],
\end{equation*}
where $F_\mu$ denotes the cumulative distribution function associated with the measure $\mu$ \citep{gneitingRaftery2007}.  The CRPS is strictly proper with respect to the class of probability distributions with finite first moment, and its divergence function is given by
\begin{equation*}
 \mathbb{E}_{X \sim \mu}[\operatorname{CRPS}(\nu, X)] - \mathbb{E}_{X \sim \mu}[\operatorname{CRPS}(\mu, X)] = \int (F_\mu(y)-F_\nu(y))^2\; \mathrm{d}y.
\end{equation*}
In the higher-dimensional case the natural extension of the CRPS is the \emph{energy score}
\begin{equation}\label{eq:energy_score}
\mathrm{ES}(\mu,x)\coloneqq \mathbb{E}_{X\sim \mu}[|X-x|^{\zeta}]-\frac{1}{2}\mathbb{E}_{X,X'\overset{iid}{\sim} \mu}\big[|X-X'|^{\zeta}\big],
\end{equation}
where $\zeta\in(0,2)$. The associated divergence function is given by
\begin{equation}\label{eq:energy_distance}
d_{\mathrm{ES}}^{\zeta}(\mu,\nu) = \mathbb{E}_{Y \sim \mu, Z \sim \nu}[|Y - Z |^{\zeta}] - \frac{1}{2}\mathbb{E}_{Y, Y^{\prime} \overset{\text{iid}}{\sim} \mu}[|Y - Y^{\prime} |^{\zeta}] -  \frac{1}{2}\mathbb{E}_{Z, Z^{\prime} \overset{\text{iid}}{\sim} \nu}[|Z - Z^{\prime} |^{\zeta}]. 
\end{equation}
This is the square root of the energy distance \citep{SZEKELY20131249} up to the factor $2$. By \citet[Theorem 4]{gneitingRaftery2007}, the energy score is strictly proper with respect to the class of probability distributions such that $\mathbb{E}_{X \sim \mu}[|X|^{\zeta}]< \infty$. For $d=\zeta=1$ we recover the CRPS.

\subsection{The Fourier score}
In this work we will study a generalization of the energy score.

\begin{definition}\label{def}
  For a distributional forecast $\mu$ on $\mathbb{R}^d$ and an outcome $y\in \mathbb{R}^d$, the \emph{Fourier score} is defined by
  \begin{equation}\label{def:fourier_score}
      \FS_\gamma(\mu,y)\coloneqq\begin{cases}
      \displaystyle\int_{\mathbb R^{d}}\frac{|\varphi_\mu(u)-e^{\i\langle u,y\rangle}|^2}{|u|^\gamma} \; \mathrm{d} u,\qquad &\gamma\in(d,d+2),\\
      \displaystyle \int_{\mathbb{R}^{d}} \frac{|\varphi_{\mu}(u)|^2-2 \operatorname{Re}\big(\varphi_{\mu}(u) e^{-\i \langle u, y\rangle}\big) + \mathds{1}_{|u|\leq c_{d}}}{|u|^\gamma} \; \mathrm{d} u,\qquad &\gamma=d,\\
      \displaystyle\int_{\mathbb{R}^{d}} \frac{|\varphi_{\mu}(u)|^2-2 \operatorname{Re}\big(\varphi_{\mu}(u) e^{-\i \langle u, y\rangle}\big)}{|u|^\gamma} \; \mathrm{d} u,\qquad &\gamma\in(0,d),\\[0.3cm]
      \displaystyle \int_{\mathbb{R}^{d}} p_{\mu}(x)^2\; \mathrm{d}x - 2 \, p_\mu(y),\qquad &\gamma=0,
      \end{cases}
  \end{equation}
where the characteristic function and the density (if existent) of $\mu$ are denoted by $\varphi_\mu$ and $p_\mu$, respectively, and where $c_{d}>0$ is an arbitrary constant that may depend on $d$.
\end{definition}
For $\gamma>d$ the Fourier score was introduced by 
\citet{gneitingRaftery2007}. 
In this case $\FS_\gamma$ coincides the with energy score $\textrm{ES}_\zeta$ where $\zeta = \gamma - d$. Note that this first definition of the Fourier score is indeed only possible for $\gamma>d$ since otherwise $\int_{\mathbb{R}^{d}}|u|^{-\gamma}|\varphi_{\mu}(u) - e^{\i\langle u, y \rangle}|^2\; \mathrm{d}u = \infty,
$ 
due to $|\varphi_\mu(u)|\to 0$ for $|u|\to\infty$ by the Riemann-Lebesgue lemma and $\int_{|u|>1}|u|^{\gamma-d}\mathrm du=\infty$ for $\gamma\le d$.

In order to ensure that $\FS_\gamma$ is well defined for $\gamma\in[0,d)$ we require $\int_{|u|\ge1}|u|^{-\gamma}|\varphi_\mu(u)|\d u<\infty$ which is a mild regularity condition on $\mu$. Note that the condition becomes weaker for larger $\gamma$.  The cases $\gamma\in\{0,d\}$ are special. For $\gamma=0$ we recover the quadratic score of \citet{Matheson1976}. In this case neither the Fourier score representation for $\gamma>d$ nor for $\gamma<d$ are well defined. A concrete parameter $c_{d}$ that aligns with an equivalent representation of \eqref{def:fourier_score} will be chosen later. 

The following result suggests that the above definition is indeed the natural generalization of the Fourier score.

\begin{proposition}\label{prop:fourierScore}
 Let 
 \begin{equation*}
     \mathcal{P}^{\operatorname{FS}}_{\gamma}\coloneqq \begin{cases}
\{\mu \colon \mathbb{E}_{X \sim \mu}[|X|^{\gamma - d}]< \infty\},\qquad &\gamma\in(d,d+2),\\
\{\mu \colon p_{\mu} \in L^2, \, \mathbb{E}_{X \sim \mu}[|X|^{q}]< \infty \text{ for some } q >0\},\qquad &\gamma=d,\\
\{\mu \colon p_{\mu} \in L^r, \text{ for some }r>\frac{d}{\gamma}\} , \qquad &\gamma \in (0,d),\\
\{\mu \colon p_{\mu} \in L^2\},\qquad &\gamma=0.
     \end{cases}
 \end{equation*}
For all $\gamma\in[0,d+2)$ the scoring rule $\FS_\gamma$ is strictly proper with respect to the corresponding class $\mathcal{P}_{\operatorname{FS}_\gamma}$ and the discrepancy associated to $\FS_\gamma$ is proportional to $d_{\FS,\gamma}$ from \eqref{def:fourier_norm}. 
\end{proposition}

As noted, when $\gamma \in (d,d+2)$ the Fourier score coincides with the energy score.  It turns out that relations to the energy score extend to the case $\gamma \in (0,d]$ in peculiar ways. 

\begin{theorem}\label{prop:energy}
   Suppose $\mu \in \mathcal{P}_{\gamma}^{\operatorname{FS}}$, then the Fourier score admits the representation 
\begin{equation*}
    \FS_\gamma(\mu,y) \asymp_{\gamma, d} \begin{cases}
   2 \, \mathbb{E}_{Y \sim \mu}\big[ |Y-y |^{\gamma -d}\big] - \mathbb{E}_{Y, Y^{\prime} \sim \mu}\big[ |Y-Y^{\prime} |^{\gamma - d}\big]  , \qquad & \gamma \in (d,d+2),\\
  2 \, \mathbb{E}_{Y \sim \mu}\big[ \log|Y-y |\big]  - \mathbb{E}_{Y, Y^{\prime} \sim \mu}\big[ \log|Y-Y^{\prime} |\big] , \qquad & \gamma =d,\\
   \mathbb{E}_{Y, Y^{\prime} \sim \mu}\big[ |Y-Y^{\prime} |^{\gamma - d}\big] - 2 \, \mathbb{E}_{Y \sim \mu}\big[ |Y-y |^{\gamma -d}\big]   , \qquad & \gamma \in (0,d),\\
        \mathbb E_{Y\sim\mu}[p_{\mu}(Y)]-2p_{\mu}(y),& \gamma=0,
    \end{cases}
\end{equation*}    
where $\asymp_{\gamma, d}$ denotes equality up to a multiplicative constant that depends only on $\gamma, d$ and where for $\gamma=d$ the parameter $c_{d}$ in \eqref{def:fourier_score} is chosen as
  \begin{equation*}
      c_d \coloneqq \begin{cases}
          2 \exp \Big(- \gamma_{e} +\sum_{k = 1}^{\frac{d}{2}-1}\frac{1}{2k} \Big),\qquad  & d\text{ even},\\
          \exp \Big(- \gamma_{e} +\sum_{k = 1}^{\frac{d-1}{2}}\frac{1}{2k-1} \Big),\qquad  & d\text{ odd},
      \end{cases}
  \end{equation*}
  with $\gamma_{e}$ the Euler–Mascheroni constant.
\end{theorem}

Note that the $L^r$ condition in $\mathcal{P}_{\gamma}^{\operatorname{FS}}$ under $\gamma\in(0,d)$ implies finite moments $\E_{Y\sim\mu}[|Y|^{\gamma-d}]$.  The case $\gamma=d$ relates to recent work by \cite{henze2026logarithmic} who investigate the limit case of the energy distance as $\zeta \to 0$ in \eqref{eq:energy_distance}.  Their considerations yield equality up to a multiplicative constant $c_{\operatorname{log}}$,
\begin{equation*}
 2 \mathbb{E}\big[ \log |X-Y|\big]-\mathbb{E}\big[ \log |X-X^{\prime}|\big]-\mathbb{E} \big[\log |Y-Y^{\prime}|\big]  =c_{\operatorname{log}}\int_{\mathbb{R}^{d}} \frac{|\varphi_\mu(u)-\varphi_\nu(u)|^2}{
 |u|^{d}} \; \mathrm{d} u ,
\end{equation*}
if the right side is finite, and thus motivate the logarithmic representation. We use a result by \cite{Frerick2024-vh}, which leads to the specific choice of $c_d$ in \Cref{prop:energy}. Using the approach of \cite{henze2026logarithmic} one can find explicit multiplicative constants that render $\operatorname{FS}_{\gamma}$ continuous in $\gamma$, and we refer to Appendix~\ref{sec:smooth_gamma} for details.

It is well known that if $\gamma \in (d,d+2)$, then $\FS_\gamma$ belongs to the class of kernel scores as studied by \citet[Section 5.1]{gneitingRaftery2007} and \citet[Section 3.1]{Waghmare2026}.  By Theorem 8 of \citet{Waghmare2026} the energy score $\FS_\gamma$ is the only isotropic and translation invariant kernel score that is homogeneous of order $\gamma - d > 0$, up to positive multiplicative constants.  If $\gamma \in (0,d)$, then $\FS_\gamma$ is an isotropic and translation invariant proper score that is homogeneous of order $\gamma - d < 0$, but is not a kernel score.  However, the representation is Theorem \ref{prop:energy} resembles the kernel score construction and relates closely to the construction in Theorem 5 of \citet{gneitingRaftery2007}, which is based on theory developed by \citet{Mattner1997}.  Following this line of research, analogues of Theorem 5 in \citet{gneitingRaftery2007} can be developed that allow for the construction of general classes of multivariate proper scoring rules for density forecasts, including but not limited to the Fourier scores.

\subsection{Relation to other divergence measures}
\label{sec:relation}
A key property of the Fourier divergence is that it spans a wide range of strength-levels: from a density level distance for $\gamma = 0$ up to a energy distance for $\gamma \in (d, d+2)$. An interesting question is where common distances can be located in this regime. 
We are going to focus on three discrepancy measures, the Wasserstein distance, the total variation distance and the distance of the means. 

For $\gamma = 0$, the Fourier divergence is, up to constants, the squared $L^2$ distance. For densities uniformly bounded from below by some $p_{\min} > 0$, $d_{\FS,2}(\mu,\nu)$ is thus equivalent to the $\chi^2$-divergence $\chi^2(\mu,\nu)=\int(\frac{\d\mu}{\d\nu}-1)^2\d \nu$ (for $\mu\ll\nu$). In particular, we can relate $d_{\FS,2}(\mu,\nu)$ to the total variation distance $\operatorname{TV}(\mu, \nu)$ and the Kullback-Leibler divergence $\operatorname{KL}(\mu, \nu)$ via
\begin{equation*}
      \operatorname{TV}(\mu, \nu)
      \le \sqrt{\operatorname{KL}(\mu, \nu)}
      \le \sqrt{\chi^2(\mu, \nu)}
      \le \sqrt{p_{\min}^{-1}d_{\FS,0}(\mu, \nu)},
\end{equation*}
cf.\ \citet[Equation (2.27)]{tsybakov2009},
which also indicates the relation between the logarithmic score and the Fourier score for $\gamma = 0$.

In order to relate the Fourier divergence to the Wasserstein distance, we first derive a variational characterization: Since $\FS_\gamma(\mu,\nu)$ corresponds to a homogeneous Sobolev norm 
$$ 
\|f\|_{\dot H^s}^2=\int_{\mathbb R^{d}}|u|^{2s}|\mathcal F f(u)|^2\d u$$
with negative regularity $s=-\gamma/2$, duality of Sobolev spaces yields
\begin{equation}\label{eq:variational}
  d_{\FS,\gamma}(\mu,\nu)^{1/2}= \Big(\int_{\mathbb{R}^d}\frac{|\varphi_{\mu}(u) - \varphi_{\nu}(u)|^2}{|u|^\gamma}\; \mathrm{d}u\Big)^{1/2}
  =(2\pi)^{d/2} \sup_{\|f\|_{\dot H^{\gamma/2}}\leq 1} \mathbb{E}_{\substack{X \sim \mu\\ Y \sim \nu}}[f(X)-f(Y)].
\end{equation}
Note that the homogeneous Sobolev spaces behave in some aspects different than the classical inhomogeneous Sobolev spaces. In particular, a function with bounded $\|\cdot\|_{\dot H^s}^2$ is in general only locally $L^2$-integrable, but not a global $L^2$-function. However, we have the embeddings $\dot H^{\gamma/2}\subset L^p$ for $\gamma\in[0,d)$ and $p=2/(1-\frac{\gamma}{d})$ as well as $\dot H^{\gamma/2}\subset C^\alpha$ for $\gamma\in(d,d+2)$ and $\alpha=(\gamma-d)/2$, see \citet[Theorem 1.38 and Theorem 1.50]{bahouri2011fourier}.

In the special case $\gamma=2$, we obtain
\begin{equation}\label{eq:Wassersteinlike}
    d_{\FS,2}(\mu,\nu)^{1/2}= (2\pi)^{d/2} \sup_{\| \nabla f\|_{L^2}\leq 1} \mathbb{E}_{\substack{X \sim \mu\\ Y \sim \nu}}[f(X)-f(Y)].
\end{equation}
In view of the dual form $\mathsf{W}_1(\mu, \nu) = \sup_{f \in \operatorname{Lip}(1)} \mathbb{E}_{\substack{X \sim \mu\\ Y \sim \nu}}[f(X)-f(Y)]$ of the Wasserstein-$1$ distance
we find that if the support of both $\mu$ and $\nu$ is bounded and both measures have densities in $L^2$, 
\begin{equation*}
    \mathsf{W}_1(\mu, \nu)\lesssim d_{\FS,2}(\mu, \nu)^{1/2} \lesssim \mathsf{W}_1(\mu, \nu)^{\frac{2}{d +2}},
\end{equation*}
where the first bound follows directly form the dual form of the Wasserstein-$1$ distance, see \citet[Theorem 5.10]{Villani2008}, combined with \eqref{eq:Wassersteinlike} and the second bound is shown in \Cref{sec:upper_bound_Wasserstein}. We note that bounded support is only required for the lower bound and the $L^2$-densities are only needed in the upper bound. 
\cite{peyre2018comparison} showed $\mathsf{W}_2(\mu, \nu)\lesssim d_{\FS,2}(\mu, \nu)^{1/2}$ in the same setting if one of the measures is bounded from below on its support.

These upper bounds are practically useful since Wasserstein distances are in general hard to calculate for $d \neq 1$ and convergence in the Fourier score with $\gamma = 2$ implies convergence in $\mathsf{W}_1$ and vice versa.  

The Fourier divergence also recovers a Wasserstein-like behavior with respect to lower dimensional structures, if the co-dimension of the manifold is sufficiently large.
For instance, let $Y$ have a smooth density with compact support on a smooth $m$-dimensional submanifold $\mathcal M\subset\mathbb R^{d}$ and set $Z=Y+\varepsilon$ 
with $\varepsilon$ independent of $Y$ and $0 <\mathbb{E}[|\varepsilon|]< \infty$ . Then
\begin{equation*}
     d_{\FS,\gamma}(\mathbb P^Y,\mathbb P^Z) \lesssim   \|p_{Y}\|^2_{L^2(\mathcal{M})} \begin{cases}
       \mathbb{E}[|\varepsilon|]^{\gamma - (d-m)}, \quad &d-m < \gamma < d-m + 2,\\
        \mathbb{E}[|\varepsilon|]^{2}, \quad & d-m + 2 < \gamma < d + 2.
     \end{cases}
\end{equation*}
The details and derivation of this bound can be found in \Cref{sec:Wasserstein_behavior}. Particularly, for $\gamma < d-m$ it is possible to construct counterexamples to such bounds depending on $\mathbb{E}[|\varepsilon|]$. Therefore, we can interpret $\gamma$ as a 'dimension reduction budget', which allows any kind of co-dimension for $\gamma > d$.

For $\zeta = 2$, \citet[Proposition 2 (ii)]{SZEKELY20131249} showed that the squared energy distance \eqref{eq:energy_distance} collapses into the squared error between the means,
\begin{equation*}
    d_{\mathrm{ES}}^{2}(\mu, \nu) = |\mathbb{E}_{X \sim \mu}[X] - \mathbb{E}_{Y \sim \nu}[Y]|^2. 
\end{equation*}
While the equivalence between the Energy distance with $\zeta$ and the Fourier divergence with $\gamma = d + \zeta $ holds only for $\zeta \in (0,2)$ and thus $\gamma \in (d, d+2)$, the same type of behavior can be seen in the limit 
\begin{equation*}
      d_{\FS,\gamma}(\mu, \nu) \gtrsim \frac{|\mathbb{E}_{X \sim \mu}[X] - \mathbb{E}_{Y \sim \nu}[Y]|^2}{d+2-\gamma}, \quad \gamma \uparrow d+2.
\end{equation*}
The derivation of this bound can be found in \Cref{sec:mean_difference}.

\section{Minimax analysis in terms of the Fourier score}\label{sec:rates_fourier_score}

The aim of this section is to develop a minimax theory for conditional distribution estimation in the Fourier divergence and thus in the risk associated to the Fourier score. The resulting convergence rates then quantify the statistical difficulty of distribution estimation with respect to a full range of loss function. In this section, the dimension of the target space is denoted by $d_{\mathrm{y}}$ and the dimension of the covariates is denoted by $d_{\mathrm{x}}$.

To this end, we first introduce a suitable smoothness class. Note that any joint distribution can be decomposed into $\mathbb P_{X,Y}=\mathbb P_X\otimes\mathbb P_{Y|X}$ where the conditional distributions $\mathbb P_{Y|X}$ or more specifically the Markov kernel $x\mapsto \mathbb P_{Y|X=x}$ is the quantity of interest.
The smoothness of the conditional densities in the response variable will be measured in Sobolev norm, while the regularity with respect to the covariables is quantified via a H\"older type regularity with respect to the norm in Fourier domain
\[
  \|f\|_\gamma=\Big(\int_{\mathbb R^{d_{\mathrm{y}}}}\frac{|f(u)|^2}{|u|^\gamma}\d u\Big)^{1/2},
\]
from Definition~\ref{def} which is naturally linked to the Fourier divergence from \eqref{def:fourier_norm}.

\begin{definition}
For $\alpha,\beta>0$ and some $\Gamma,L>0$ we define $\mathcal P^{\operatorname{reg}}_{\alpha,\beta}=\mathcal P^{\operatorname{reg}}_{\alpha,\beta}(\Gamma,L)$ as the set of all conditional probability distributions $\mathbb P_{Y|X}$ whose conditional densities $p_{Y|X=x}$ and their characteristic functions $\varphi_x:=\mathcal Fp_{Y|X=x}$ satisfy:
\begin{enumerate}
    \item $p_{Y|X=x}\in H^\beta(\Gamma)$ for the Sobolev ellipsoid on $\R^{d_{\mathrm{y}}}$
\begin{equation}\label{def:fractional_sobolev_space}
H^{\beta}(\Gamma):=\Big\{ f\colon \R^{d_{\mathrm{y}}}\to\mathbb{R}\,\Big|\, \|f\|_{H^\beta}\le\Gamma\Big\}\quad\text{for}\quad \|f\|_{H^\beta}:=\Big(\int\big(1+|u|^2\big)^\beta|\mathcal{F}f(u)|^2\; \mathrm{d} u\Big)^{1 / 2},
\end{equation}
  \item $x \mapsto \varphi_x$ is $\alpha$-smooth in the sense that for $\lfloor\alpha\rfloor = \max\{m\in\mathbb N:m<\alpha\}$ all partial derivatives $\partial^{\nu}_x \varphi_x$ exist for $|\nu| \leq \lfloor\alpha\rfloor$ and 
\begin{equation}\label{eq:hoelder_assumption}
    \sup _{x \neq x^{\prime}} \frac{\big\|\partial_x^\nu \varphi_x-\partial_x^\nu \varphi_{x^{\prime}}\big\|_\gamma}{|x-x^{\prime}|^{\alpha-\lfloor\alpha\rfloor}} \leq L \quad \text { for all }|\nu|=\lfloor\alpha\rfloor.
\end{equation}
\end{enumerate}
\end{definition}

Moreover, we will assume that the marginal distributions $\mathbb P_X$ are supported in $(0,1)^{d_{\mathrm{x}}}$ and admit densities $p_X$ such that
\begin{equation*}
    0<p_{\min}\leq p_X(x) \leq p_{\max}< \infty\qquad\text{for all }x \in \operatorname{supp}(p_X).
\end{equation*} 
Comparing $\mathcal{P}_{\alpha, \beta}^{\operatorname{reg}}$ to the set $\{\mathbb{P}_{Y|X} \colon \mathbb{P}_{Y|X=x} \in \mathcal{P}^{\operatorname{FS}}_{\gamma}\}$, we recover different regimes: for $\gamma = 0$,  $\mathbb{P}_{Y|X}  \in \mathcal{P}_{\alpha, \beta}^{\operatorname{reg}}$ implies $\mathbb{P}_{Y|X}  \in \mathcal{P}^{\operatorname{FS}}_{\gamma}$ straightforwardly. For $\gamma \in (0, d)$ and $\beta$ such that $\gamma + \beta > d/2$, embedding of inhomogenous Sobolev spaces, see \citet[Theorem 1.66]{bahouri2011fourier}, yields that every $\mathbb{P}_{Y|X}  \in \mathcal{P}_{\alpha, \beta}^{\operatorname{reg}}$ is also part of the set $\mathcal{P}^{\operatorname{FS}}_{\gamma}$. For $\gamma + \beta \leq d/2$, there is no such relation. 
For $\gamma \geq d$, the set $\mathcal{P}^{\operatorname{FS}}_{\gamma}$ requires a moment condition while $\mathcal{P}_{\alpha, \beta}^{\operatorname{reg}}$ demands for a density. Hence there is also no relation in this case.
We note that the Fourier divergence between two distributions can be finite even though the associated energy score is not proper for the corresponding class of distributions. This can directly be seen in the proof of \Cref{prop:fourierScore}. 

\subsection{Lower bound}\label{sec:lower_bound}
For the class $\mathcal{P}^{\operatorname{reg}}_{\alpha,\beta}$ we obtain a lower bound for the estimation of the conditional distribution in Fourier score.

\begin{theorem}\label{thm:cond_denstiy_estimation_lower_bound}
	We have 
	\begin{equation*}
		\inf_{\hat{\mathbb P}_{Y|X}} \sup_{\mathbb P_{Y|X} \in \mathcal{P}^{\operatorname{reg}}_{\alpha,\beta}} \mathbb{E}_X\big[d_{\FS,\gamma}(\hat{\mathbb P}_{Y|X},\mathbb P_{Y|X})\big] \gtrsim \begin{cases}
			n^{-\frac{2}{d_{\mathrm{x}}/\alpha+2}}, & \gamma \geq d_{\mathrm{y}},\\
		n^{- \frac{2 + \gamma/\beta}{2  + d_{\mathrm{x}}/\alpha + d_{\mathrm{y}}/\beta + \gamma d_{\mathrm{x}} /(2 \alpha\beta)}}, & \gamma < d_{\mathrm{y}}.
		\end{cases}
	\end{equation*}		
\end{theorem}
The proof follows the classical structure of \cite{tsybakov2009} for proving nonparametric lower bounds and is particularly inspired by \cite{li2022minimax}, who investigate minimax estimation for conditional distributions with respect to the 
total variation norm.

We observe a phase transition at $\gamma=d_{\mathrm{y}}$.
For $\gamma \ge d_{\mathrm{y}}$ the lower bound coincides with the lower bounds for the mean regression problem  evaluated in the weighted $L^2$ distance, see \citet[Theorem 3.2]{Gyorfi2002-bt}. If $\gamma < d_{\mathrm{y}}$, the lower bound on the rate is sensitive to $\beta$-smoothness in the target space and $\alpha$-smoothness the covariate space and is hence anisotropic. In particular, for $\gamma=0$, we recover an anisotropic rate as in \cite{li2022minimax}. In case of $d_{\mathrm{y}}  = 1$ and $\gamma=2$, i.e.\ for the CRPS, we recover the same lower bound as \cite{pic2023, schmidt2024generative}. Therefore, our result directly extends their work to higher dimensions and other scales $\gamma$.

 \subsection{Upper bound}\label{sec:rate_NW_estimator}

The lower bound in \Cref{thm:cond_denstiy_estimation_lower_bound} turns out to be sharp up to the logarithmic factor in case $\gamma = d_{\mathrm{y}}$. 

\begin{theorem}\label{thm:upper_bound_NW}
 	Assume that $\mathbb P_{Y|X}^* \in \mathcal{P}^{\operatorname{reg}}_{\alpha,\beta}$ and that $\mathbb P^*_{Y|X}$ admits finite conditional moments up to order $2$. Then there is an estimator $\hat{\mathbb P}_{Y|X}$ such that
 	\begin{equation*}
 		\mathbb{E}_{(X_1, Y_1), ... ,(X_n, Y_n), \bar{X}_1}\big[d_{\FS,\gamma}(\hat{\mathbb P}_{Y|\bar{X}_1},\mathbb P_{Y|\bar{X}_1})\big]\lesssim \begin{cases}
 			n^{-\frac{2}{2+d_{\mathrm{x}}/\alpha}}, & \gamma \in ( d_{\mathrm{y}},d_{\mathrm{y}}+2), \\
 			n^{-\frac{2}{2+d_{\mathrm{x}}/\alpha}} \log(n), & \gamma = d_{\mathrm{y}},\\
 			n^{- \frac{2+ \gamma/\beta}{2 + d_{\mathrm{x}}/\alpha + d_{\mathrm{y}}/\beta  + \gamma d_{\mathrm{x}} /(2 \alpha \beta)}}, & \gamma \in [0, d_{\mathrm{y}}).
 		\end{cases}
 	\end{equation*}
 \end{theorem}
We conclude that the rate is minimax optimal up to the logarithmic factor for the class $\mathcal{P}^{\operatorname{reg}}_{\alpha,\beta}$. 
The logarithmic factor in case $\gamma = d_{\mathrm{y}}$ is typical for boundary cases between different convergence regimes.  
Notably, in case $\gamma > d_{\mathrm{y}}$ the fast rate coincides with the rate that can be attained for the mean regression problem. In particular, the popular energy score is in the upper, fast rate regime and is thus  less sensitive with respect to the reconstruction of the conditional densities. 
\medskip 

In order to prove \Cref{thm:upper_bound_NW}, we employ an estimator that attains the desired rate of convergence. 
A natural and easy to implement candidate is the \emph{Nadaraya–Watson type conditional kernel density estimator} 
\begin{align}\label{eq:NW_estimator_intro}
	\mathring{p}(y|x) =& \frac{\sum_{i=1}^{n}K^{\mathrm{y}}_{h_{y}}(y-Y_{i})K_{h_{x}}^{\text{x}}(x-X_{i})}{\sum_{i=1}^{n}K_{h_{x}}^{\text{x}}(x-X_{i})}\\
    =&\sum_{i=1}^nw_i(x)K^{\mathrm{y}}_{h_{y}}(y-Y_{i})\qquad\text{for}\qquad w_i(x)=\frac{K_{h_{x}}^{\text{x}}(x-X_{i})}{\sum_{i=1}^{n}K_{h_{x}}^{\text{x}}(x-X_{i})},\notag
\end{align} 
where $K^{\mathrm{y}}$ and $K^{\mathrm{x}}$ are kernel functions,  $h_{\mathrm{y}}, h_{\mathrm{x}} \in(0,1)$ are bandwidths and we write $K^{\mathrm{x}}_{h_{\mathrm{x}}}=h_{\mathrm{x}}^{-d_{\mathrm{x}}}K^{\mathrm{x}}(\cdot/h_{\mathrm{x}})$ and $K^{\mathrm{y}}_{h_{\mathrm{y}}}=h_{\mathrm{y}}^{-d_{\mathrm{y}}}K^{\mathrm{y}}(\cdot/h_{\mathrm{y}})$. The first representation is naturally given as the quotient of the estimated joint density and the marginal density and goes back to \cite{Rosenblatt1969}. 
It is also the natural kernel density estimation counterpart to the conditional distribution function estimator by \cite{hall1999} where $K_{h_{\mathrm{y}}}^{\text y}$ is replaced by $\mathbf 1\{Y_i\le y\}$. The second representation has the flavor of the Nadaraya-Watson estimator in regression and opens the door to a generalization to higher order \emph{local polynomial conditional kernel density estimator}, introduced by \cite{Fan1996}.
We note that this method can also be adapted to be boundary adaptive, see \cite{cattaneo2024boundary}, but for our purpose, the plain local polynomial estimator will be sufficient.

We will show that this local polynomial approach can achieve optimal rates with respect to the Fourier divergence. Recall that a function $K \colon \mathbb{R}^d \rightarrow \mathbb{R}$ with $\|K\|_1 < \infty$ is called a kernel of order $\ell\in\mathbb N$ if 
 \begin{equation*}
 	\int K(u) \; \mathrm{d} u=1, \qquad \int u^j K(u)\; \mathrm{d} u=0,\quad 1 \leq |j|\leq \ell -1 , \qquad \int |u|^{\ell}|K(u)| \; \mathrm{d}u < \infty.
 \end{equation*}
In the Fourier domain, the order condition is equivalent to
$| \mathcal F K(u)-1| \lesssim |u|^{\ell}$ for $u \rightarrow 0.$
Set $m:=|\{\nu \in \mathbb{N}_0^{d_{\mathrm{x}}}:|\nu| \leq \ell\}|$ and define the vector of all monomials up to degree $\ell$ as $V \colon \mathbb{R}^{d_{\mathrm{x}}} \rightarrow \mathbb{R}^m$ with
\begin{equation}
V(x)\coloneqq\left(\frac{x^\nu}{\nu!}\right)_{|\nu| \leq \ell}.
\end{equation}
The local polynomial estimator for the conditional density relies on the minimiser
\begin{equation*}
    \hat{\theta}_n(x, y) \in \arg \min _{\theta \in \mathbb{R}^m} \sum_{i=1}^n\Big[\frac{1}{h_{\mathrm{y}}^{d_{\mathrm{y}}}} K^{\mathrm{y}}\Big(\frac{Y_i-y}{h_{\mathrm{y}}}\Big)-\theta^{\top} V\left(\frac{X_i-x}{h_{\mathrm{x}}}\right)\Big]^2 K^{\mathrm{x}}\left(\frac{X_i-x}{h_{\mathrm{x}}}\right).
\end{equation*}
In terms of the matrix
\begin{equation*}
    B_{nx} \coloneqq \sum_{i=1}^n  V\left(\frac{X_i-x}{h_{\mathrm{x}}}\right)  V\left(\frac{X_i-x}{h_{\mathrm{x}}}\right)^{\top}K^{\mathrm{x}}\left(\frac{X_i-x}{h_{\mathrm{x}}}\right)\in\R^{m\times m}
\end{equation*}
the unique solution of the above minimisation problem is
\begin{equation*}
    \hat{\theta}_n(x, y)=B_{nx} ^{-1} \sum_{i=1}^n K^{\mathrm{x}}\left(\frac{X_i-x}{h_{\mathrm{x}}}\right)V\left(\frac{X_i-x}{h_{\mathrm{x}}}\right) \frac{1}{h_{\mathrm{y}}^{d_{\mathrm{y}}}} K^{\mathrm{y}}\left(\frac{Y_i-y}{h_{\mathrm{y}}}\right)
\end{equation*}
if $B_{nx} $ is invertible. In this case, an estimator of the conditional density is given by the first component of $\hat{\theta}_n(x, y)$.
If $B_{nx} $ is invertible, but the smallest eigenvalue is close to $0$, $\hat{\theta}_n(x, y)$ becomes arbitrarily hard to control. Thus, we implement a fallback-option, which will be active with rapidly decreasing probability. For some constants $C_{\mathcal A},C_{\mathcal E}>0$ (explicitly given in Section~\ref{sec:proofUpperBound}) and for $x \in \operatorname{supp}(p_X)$ we define the events 
    \begin{equation*}
        \mathcal{A}_{n x}\coloneqq\Big\{\sum_{i =1}^n \mathds{1}\Big\{K^{\mathrm{x}}\Big( \frac{X_i-x}{h_{\mathrm{x}}}\Big)>0 \Big\} \leq C_{\mathcal{A}} n h_{\mathrm{x}}^{d_{\mathrm{x}}}\Big\}\quad\text{and} \quad \mathcal{E}_{nx} \coloneqq\Big\{ \lambda_{\min}(B_{nx})\geq  C_{\mathcal{E}} nh_{\mathrm{x}}^{d_{\mathrm{x}}} \Big\}.
    \end{equation*} 
Then the estimated conditional distribution $\hat{\mathbb P}_{Y|X}$ is defined via $\hat{p}^{(\ell)}(y|x)$ for the truncated local polynomial density estimator of order $\ell$ as
\begin{equation}\label{eq:local_polynomial_estimator}
    \tilde{p}^{(\ell)}(y|x) \coloneqq \begin{cases}
        e_1^{\top}\hat{\theta}_n(x, y), & \text{on } \mathcal{A}_{nx} \cap \mathcal{E}_{nx},\\
        (2\pi)^{- \frac{d_{\mathrm{y}}}{2}}\exp(- \frac{|y|^2}{2}), & \text{else},
    \end{cases}
\end{equation}
where $e_1$ denotes the first canonical basis vector.
For $\ell =0$ we recover the Nadaraya-Watson estimator \eqref{eq:NW_estimator_intro} as long as the denominator is not too small. 
 \begin{theorem}\label{thm:ratelocpoly} In the situation of \Cref{thm:upper_bound_NW},
let $K^{\mathrm x}$ be a nonnegative and compactly supported kernel with $\|K^{\mathrm x}\|_{\infty}< \infty$, which is strictly positive in a neighborhood of the origin. Moreover, let $K^{\mathrm y}$ be a kernel of order $\lceil \beta+\gamma / 2\rceil$.
  We have
  \begin{align*}
		&\mathbb{E}_{(X_1, Y_1), ... ,(X_n, Y_n), \bar{X}_1}\big[d_{\FS,\gamma}(\hat{\mathbb P}_{Y|\bar{X}_1},\mathbb P_{Y|\bar{X}_1})\big]\\
        &\qquad\qquad\lesssim e^{-cnh_{\mathrm{x}}^{d_{\mathrm{x}}}} +h_{\mathrm{x}}^{2\alpha} + h_{\mathrm{y}}^{2\beta + \gamma}+ \begin{cases}
			 n^{-1}h_{\mathrm{x}}^{-d_{\mathrm{x}}}h_{\mathrm{y}}^{-d_{\mathrm{y}}+\gamma},& \gamma < d_{\mathrm{y}},\\
			 	n^{-1}h_{\mathrm{x}}^{-d_{\mathrm{x}}} \log(h_{\mathrm{y}}^{-1}), & \gamma = d_{\mathrm{y}}, \\
			 n^{-1}h_{\mathrm{x}}^{-d_{\mathrm{x}}},& \gamma >d_{\mathrm{y}}.
		\end{cases}
	\end{align*}
\end{theorem}
This upper bound shows a classical behavior. The first term is the small probability, that $\mathcal{A}_{nx} \cap \mathcal{E}_{nx}$ does not hold. The approximation error in $x$- and $y$-direction is bounded by $h_{\mathrm{x}}^{2\alpha}$ and $h_{\mathrm{y}}^{2\beta + \gamma}$, respectively. The last term originates from the stochastic error. In all cases we see the bias variance trade-off in $x$-direction, while the trade-off in the smoothing in $y$-direction only occurs for $\gamma\le d_{\mathrm{y}}$.  

The upper bound in \Cref{thm:upper_bound_NW} is a corollary from Theorem~\ref{thm:ratelocpoly}: The optimized bandwidths $h_{\mathrm{y}} = h_{\mathrm{x}}^{2\alpha/(2\beta+\gamma)}$ and
$$h_{\mathrm{x}}= n^{- 1/(2\alpha + d_{\mathrm{x}})}\qquad\text{ or }\qquad h_{\mathrm{x}} = n^{- (\gamma + 2\beta)/(2 \alpha (d_{\mathrm{y}}+2\beta)+d_{\mathrm{x}}(2\beta+\gamma))},$$ for $\gamma\le d_{\mathrm{y}}$ or $\gamma>d_{\mathrm{y}}$, respectively, yield the optimal rate. Particularly, in all cases $h_{\mathrm{x}}^{d_{\mathrm{x}}}n \overset{n \rightarrow \infty}{\longrightarrow}\infty$.

\section{Proofs and technical details}\label{sec_proofs_conditional}

\subsection{Proofs for \Cref{sec:proper_scoring_rules}}

\begin{proof}[Proof of \Cref{prop:fourierScore}]
For $\gamma\in(d,d+2)$ we have
\begin{equation*}
\mathbb{E}_{Y \sim \nu}\big[\FS_\gamma(\mu, Y)\big]=\int \frac{|\varphi_{\mu}(u)|^2-2\varphi_\mu(u)\varphi_{\nu}(-u)+1}{|u|^\gamma}\; \mathrm{d} u
=d_{\FS}(\mu,\nu)+\int \frac{1-|\varphi_{\nu}(u)|^2}{|u|^\gamma} \;\mathrm{d} u,
\end{equation*}
while for $\gamma\in(0,d)$ we obtain
\begin{equation*}
\mathbb{E}_{Y \sim \nu}\big[ \FS_\gamma(\mu, Y)\big]=\int \frac{|\varphi_{\mu}(u)-\varphi_{\nu}(u)|^2}{|u|^\gamma}\; \mathrm{d} u-\int \frac{|\varphi_{\nu}(u)|^2}{|u|^\gamma} \;\mathrm{d} u=d_{\FS}(\mu,\nu)-\int \frac{|\varphi_{\nu}(u)|^2}{|u|^\gamma} \;\mathrm{d} u.
\end{equation*}
For $\gamma = d$, we obtain analogously
\begin{equation*}
    \mathbb{E}_{Y \sim \nu}\big[ \FS_d(\mu, Y)\big]= d_{\FS}(\mu,\nu)+\int \frac{\mathds{1}_{|u|\leq c_d}-  |\varphi_{\nu}(u)|^2}{|u|^\gamma} \;\mathrm{d} u.
\end{equation*}
For $\gamma=0$ we have $\mathbb{E}_{Y \sim \nu} \FS_0(\mu, Y)=\|p_\mu-p_\nu\|_{L^2}^2-\|p_\nu\|_{L^2}^2$.
In all cases the last term is independent of $\mu$. Since $d_{\FS}(\mu,\nu) = 0$ if and only if $\mu = \nu$, the scoring rule $\FS_\gamma$ is strictly proper with respect to $\mathcal P_\gamma$ where the entropy terms are finite.\newline
For the case $\gamma > d$, we can use that by \citet[Lemma 1]{szekely2005}
\begin{equation*}
    \int \frac{1- |\varphi_{\nu}(u)|}{|u|^{\gamma}}\; \mathrm{d}u =   \int \frac{1-\mathbb{E}_{X, X^{\prime}\overset{\text{i.i.d.}}{\sim} \nu}[\cos(u, \langle X- X^{\prime})]}{|u|^{\gamma}}\; \mathrm{d}u = C(d, \gamma - d)\mathbb{E}_{X, X^{\prime}\overset{\text{i.i.d.}}{\sim} \nu}| X- X^{\prime}|^{\gamma -d}.
\end{equation*}
Thus, $\operatorname{FS}_{\gamma}$ is a strictly proper scoring rule with respect to the class of probability measures with finite $\gamma -d$-th moment. 
For $\gamma \in (0, d)$, we can use that
\begin{equation*}
    \int \frac{|\varphi_{\nu}(u)|^2}{|u|^{\gamma}}\; \mathrm{d}u  \leq \int_{|u|<1} \frac{1}{|u|^{\gamma}}\; \mathrm{d}u+ \int_{|u|\geq 1} \frac{|\varphi_{\nu}(u)|^2}{|u|^{\gamma}}\; \mathrm{d}u.
\end{equation*}
The first integral is finite since $\gamma \in (0, d)$. For the second integral, we first note that for $s \in (\frac{2d}{d+\gamma}, \min\{r,2\})$ we have $p_{\nu} \in L^s$. Thus combining the Hölder inequality with the Hausdorff-Young inequality  yields for $s^{\prime} = \frac{s}{s-1}$, 
\begin{equation*}
    \int_{|u|\geq 1} \frac{|\varphi_{\nu}(u)|^2}{|u|^{\gamma}}\; \mathrm{d}u \leq \|\varphi_{\nu}\|^2_{L^{s^{\prime}}}\Big(\int_{|u|\geq 1} |u|^{- \gamma s^{\prime}/(s^{\prime} - 1)} \; \mathrm{d}u\Big)^{\frac{s^{\prime} -1}{s^{\prime}}}\lesssim \|p_{\nu}\|^1_{L^s}< \infty,
\end{equation*}
where the integral over $u$ is finite since $\gamma s^{\prime}/(s^{\prime} - 1)>d$ is equivalent to $s > 2d/(d+\gamma)$. In case $\gamma = 0$, the finiteness follows directly from $p_{\nu} \in L^2$. 
For $\gamma = d$, we assume that $\nu$ has finite $q$-th moment for some $q \in (0,1)$. Then 
$
    |1-\varphi_{\nu}(u)| \lesssim |u|^{q}$.
We obtain
\begin{align*}
    \int \frac{\mathds{1}_{|u|\leq c_d}-  |\varphi_{\nu}(u)|^2}{|u|^\gamma} \;\mathrm{d} u &= \int_{|u|\leq c_d} \frac{1-  |\varphi_{\nu}(u)|^2}{|u|^\gamma} \;\mathrm{d} u -\int_{|u|>c_d} \frac{  |\varphi_{\nu}(u)|^2}{|u|^\gamma} \;\mathrm{d} u\\
    & \leq  \int_{|u|\leq c_d} \frac{|1-  \varphi_{\nu}(u)|}{|u|^\gamma} \;\mathrm{d} u - \int_{1>|u|>c_d} \frac{  |\varphi_{\nu}(u)|^2}{|u|^\gamma} \;\mathrm{d} u - \int_{|u|>1} \frac{  |\varphi_{\nu}(u)|^2}{|u|^\gamma} \;\mathrm{d} u\\
    & \lesssim  \int_{|u|\leq c_d} |u|^{q-d} \;\mathrm{d} u - \int_{1>|u|>c_d} \frac{  |\varphi_{\nu}(u)|^2}{|u|^\gamma} \;\mathrm{d} u - \int_{|u|>1}   |\varphi_{\nu}(u)|^2 \;\mathrm{d} u\\
    & \lesssim \int_0^1 r^{q-1}\; \mathrm{d}r -  \int_{1>|u|>c_d} \frac{  |\varphi_{\nu}(u)|^2}{|u|^\gamma} \;\mathrm{d} u- \|p_{\nu}\|_{L^2}^2,
\end{align*}
where the second integral is set to $0$ if $c_d > 1$. Thus, $\operatorname{FS}_{d}$ is strictly proper with respect to all probability measures with a density $p_{\nu} \in L^2$ and finite $q$-th moment for some $q >0$.
\end{proof}

\begin{proof}[Proof of \Cref{prop:energy}]  Let us first consider $\gamma\in(0,d)$. Adapting a standard argument for the analysis of the Riesz kernel in harmonic analysis 
we define the regularized score for $\varepsilon >0$
    \begin{equation*}
        S_{\varepsilon}(\mu, y) \coloneqq \int_{\mathbb{R}^{d}}e^{-\varepsilon |u|^2} \frac{|\varphi_{\mu}(u)|^2 - 2 \operatorname{Re}\big(\varphi_{\mu}(u)e^{-\mathrm{i}\langle u, y \rangle} \big)}{|u|^{\gamma}}\; \mathrm{d}u
    \end{equation*}
and define
\begin{equation*}
        H_{\varepsilon}(z)\coloneqq \int_{\mathbb{R}^d}e^{-\varepsilon |u|^2} e^{\mathrm{i}\langle u, z \rangle }|u|^{-\gamma}\; \mathrm{d}u = \int_{\mathbb{R}^d}e^{-\varepsilon |u|^2} \cos(\langle u, z \rangle )|u|^{-\gamma}\; \mathrm{d}u,
    \end{equation*}
    where the equality is due to the symmetry of $u \mapsto e^{-\varepsilon |u|^2} |u|^{-\gamma}$. Again by symmetry we obtain
    \begin{equation*}
        |\varphi_{\gamma}(u)|^2 = \mathbb{E}_{Y, Y^{\prime} \overset{\text{i.i.d.}}{\sim}\mu}\big[\cos(\langle u, Y-Y^{\prime}\rangle) \big], \quad \operatorname{Re}\big(\varphi_{\mu}(u)e^{-\mathrm{i}\langle u, y \rangle} \big) =  \mathbb{E}_{Y\sim\mu}\big[\cos(\langle u, Y-y\rangle) \big].
    \end{equation*}
    Inserting these expression and using Fubini's theorem, which is valid due to the finiteness of the unregularized score and the integrability of the regularization, leads to 
    \begin{equation*}
        S_{\varepsilon}(\mu, y) =  \mathbb{E}_{Y, Y^{\prime} \overset{\text{i.i.d.}}{\sim}\mu} \big[H_{\varepsilon}(Y-Y^{\prime})\big]- 2  \mathbb{E}_{Y\sim\mu}\big[H_{\varepsilon}(Y-y) \big].
    \end{equation*}
    Recalling the definition of the Gamma function $\Gamma(s) \coloneqq \int_0^{\infty} r^{s-1} e^{-r} \; \mathrm{d}r$, a change of variables leads for $a>0$ to
    $a^{-s}\Gamma(s)= \int_0^{\infty}t^{s-1}e^{-at}\; \mathrm{d}t.
    $ Setting $s = \frac{\gamma}{2}>0$ and $a = |u|^2>0$ leads to
    \begin{equation*}
        |u|^{-\gamma} = \frac{1}{\Gamma(\gamma/2)}\int_0^{\infty} t^{\frac{\gamma}{2}-1}e^{-t|u|^2}\; \mathrm{d}t
    \end{equation*}
    and thus
    \begin{align*}
        H_{\varepsilon}(z)& =\frac{1}{\Gamma(\gamma/2)} \int_{\mathbb{R}^d}e^{-\varepsilon |u|^2} e^{\mathrm{i}\langle u, z \rangle }\int_0^{\infty} t^{\frac{\gamma}{2}-1}e^{-t|u|^2}\; \mathrm{d}t\; \mathrm{d}u\\
        & =\frac{1}{\Gamma(\gamma/2)} \int_0^{\infty}  t^{\frac{\gamma}{2}-1} \int_{\mathbb{R}^{d_{\mathrm{y}}}}e^{-(\varepsilon+t) |u|^2} e^{\mathrm{i}\langle u, z \rangle }\; \mathrm{d}u \; \mathrm{d}t,
    \end{align*}
    where we again exchange the order of the integrals. Since the inner integral is the characteristic function of a centered $d_{\mathrm{y}}$-dimensional normal distribution with covariance matrix $(2(\varepsilon+t))^{-1}I_{d_{\mathrm{y}}}$, we obtain
    \begin{align*}
         H_{\varepsilon}(z)
         & = \frac{\pi^{d/2}}{\Gamma(\gamma/2)}  \int_0^{\infty}  (\varepsilon +t)^{- \frac{d}{2}}  t^{\frac{\gamma}{2}-1} e^{- \frac{1}{4 (\varepsilon+t)}|z|^2}\; \mathrm{d}t < \infty.
    \end{align*}
    Due to the integrability of the above function, we obtain for the limit
    \begin{align*}
        \lim_{\varepsilon \downarrow 0}H_{\varepsilon}(z) & = \frac{\pi^{d/2}}{\Gamma(\gamma/2)}  \int_0^{\infty}  t^{- \frac{d}{2}}  t^{\frac{\gamma}{2}-1} e^{- \frac{1}{4 t}|z|^2}\; \mathrm{d}t\\
        & = \frac{\pi^{d/2}}{\Gamma(\gamma/2)}  |z|^{\gamma -d } 2^{d- \gamma}\int_0^{\infty} a^{\frac{d - \gamma}{2}-1}e^{-a} \; \mathrm{d}a\\
        & = \frac{\Gamma\big( \frac{d- \gamma}{2}\big)}{\Gamma(\gamma/2)}\pi^{d/2}2^{d-\gamma}|z|^{\gamma -d}.
    \end{align*} 
    This particularly implies that for every $\gamma, d$ and $z$, there exists a constant such that
$
        |H_{\varepsilon}(z)| \lesssim  |z|^{\gamma -d_{\mathrm{y}}}.
 $ 
 Note that $p_\mu\in L^r$ for $r>d/\gamma$ implies 
 $$
  \E_{Y_\mu}[|Y-y|^{\gamma-d}]\le \int_{|y|\le1}|y|^{\gamma-d}p_\mu(y)dy+1\le \|p_\mu\|_{L^r}\Big(\int_{|y|\le1}|y|^{(\gamma-d)r/(r-1)}\Big)^{(r-1)/r}<\infty.
 $$
 We conclude
 \begin{align*}
     \FS_\gamma(\mu, y)& = \lim_{\varepsilon \downarrow 0} S_{\varepsilon}(\mu, y)\\&  =  \lim_{\varepsilon \downarrow 0} \mathbb{E}_{X, X^{\prime} \overset{\text{i.i.d.}}{\sim}\mu} \big[H_{\varepsilon}(X-X^{\prime})\big] - 2  \mathbb{E}_{X\sim\mu}\big[H_{\varepsilon}(X-y) \big]\\
     & = \lim_{\varepsilon \downarrow 0} \mathbb{E}_{X, X^{\prime} \overset{\text{i.i.d.}}{\sim}\mu} \big[H_{\varepsilon}(X-X^{\prime})\big] - 2  \lim_{\varepsilon \downarrow 0}  \mathbb{E}_{X\sim\mu}\big[H_{\varepsilon}(X-y) \big]\\
     & =  \mathbb{E}_{X, X^{\prime} \overset{\text{i.i.d.}}{\sim}\mu} \big[\lim_{\varepsilon \downarrow 0} H_{\varepsilon}(X-X^{\prime})\big] - 2   \mathbb{E}_{X\sim\mu}\big[\lim_{\varepsilon \downarrow 0}  H_{\varepsilon}(X-y) \big] \\
     & = C_{d, \gamma}  \mathbb{E}_{X, X^{\prime} \overset{\text{i.i.d.}}{\sim}\mu} \big[|X-X^{\prime}|^{\gamma - d}\big] - 2   \mathbb{E}_{X\sim\mu}\big[|X-y|^{\gamma - d} \big] , 
 \end{align*}
 where $ C_{d, \gamma} = \frac{\Gamma\big( \frac{d- \gamma}{2}\big)}{\Gamma(\gamma/2)}\pi^{d/2}2^{d-\gamma}$.\newline
For the case $\gamma = d$, we start similar to the previous case, noticing that
\begin{align*}
    |\varphi_{\mu}(u)|^2 &- 2 \mathrm{Re}\big(\varphi_{\mu}(u)e^{- \mathrm{i}\langle u, y\rangle}\big)  + \mathds{1}_{|u|\leq c_d}\\& =  \mathbb{E}_{Y, Y^{\prime} \overset{\text{i.i.d.}}{\sim}\mu}\big[\cos(\langle u, Y-Y^{\prime}\rangle)-\mathds{1}_{|u|\leq c_d} \big] - 2 \mathbb{E}_{Y\sim\mu}\big[\cos(\langle u, Y-y\rangle)-\mathds{1}_{|u|\leq c_d} \big].
\end{align*}
The claimed equality holds if for every $z \in \mathbb{R}^d\setminus \{ 0\}$
\begin{equation*}
    \int_{\mathbb{R}^d} \frac{\cos(\langle u,z \rangle)-\mathds{1}_{|u|\leq c_d}  }{|u|^d}\; \mathrm{d}u = -c^{(2)}_{d} \log|z|.
\end{equation*}
In the following, we are going to show this equality. First, we use polar coordinates to obtain
\begin{equation}\label{log_umformung_1}
        \int_{\mathbb{R}^d} \frac{\cos(\langle u,z \rangle)-\mathds{1}_{|u|\leq c_d}  }{|u|^d}\; \mathrm{d}u = \int_0^{\infty} \frac{1}{r}\Big(\int_{\mathbb{S}^{d-1}}\cos(r \langle \theta, z \rangle)\; \mathrm{d} \theta - \mathds{1}_{r \leq c_d}\omega_{d-1}\Big) \; \mathrm{d}r,
\end{equation}
where $\omega_{d-1}$ is the volume of $\mathbb{S}^{d-1}$. For every $z\in \mathbb{R}^d\setminus \{ 0\}$ there is a orthogonal matrix $U$ such that $U^{\top} z = |z|e_1$, where the first column of $U$ is $\frac{z}{|z|}$ and the other $d-1$ columns are chosen accordingly. Then using another change of variables
\begin{equation*}
    \int_{\mathbb{S}^{d-1}}\cos(r \langle \theta, z \rangle)\; \mathrm{d} \theta = \int_{\mathbb{S}^{d-1}}\cos(r \langle U^{\top}\theta,U^{\top} z \rangle)\; \mathrm{d}\theta = \int_{\mathbb{S}^{d-1}}\cos(r
    \eta_1 |z|)\; \mathrm{d}\eta.
\end{equation*}
Defining 
\begin{equation*}
    K_{d}(t)\coloneqq \frac{1}{\omega_{d-1}} \int_{\mathbb{S}^{d-1}}\cos(t \eta_1)\; \mathrm{d}\eta,
\end{equation*}
then 
\begin{equation*}
    \omega_{d-1}  K_{d}(t) = \int_{\mathbb{S}^{d-1}}\cos(t \eta_1)\; \mathrm{d}\eta = \int_{\mathbb{S}^{d-1}}e^{\mathrm{i}\langle te_1, \eta  \rangle}\; \mathrm{d}\eta = \int_{\mathbb{R}^d}e^{\mathrm{i}\langle te_1,x  \rangle}\; \mathrm{d}\sigma(x),
\end{equation*}
where $\sigma$ is the surface measure on the sphere $\mathbb{S}^{d-1}.$ Thus $K_d$ is the multiple of the Fourier transform of $\sigma$. This links $K_d$ to a certain form of the Bessel functions, see \citet[Remark 2]{Frerick2024-vh} and the references cited therein. Particularly this shows that the function $K_d$ here is the same as the function $K_d$ in \cite{Frerick2024-vh} in this special case. For \eqref{log_umformung_1}, we obtain
\begin{align*}
      \int_{\mathbb{R}^d} \frac{\cos(\langle u,z \rangle)-\mathds{1}_{|u|\leq c_d}  }{|u|^d}\; \mathrm{d}u &= \omega_{d-1}\int_0^{\infty} \frac{1}{r}\big( K_d(r|z|) - \mathds{1}_{r \leq c_d}\big) \; \mathrm{d}r\\
      & = \omega_{d-1}\int_0^{\infty} \frac{1}{s}\big( K_d(s) - \mathds{1}_{s \leq c_d |z|}\big) \; \mathrm{d}s\\
      & =  \omega_{d-1}\int_0^{\infty} \frac{1}{s}\big( K_d(s) - \mathds{1}_{s \leq c_d }\big) \; \mathrm{d}s +  \omega_{d-1}\int_0^{\infty} \frac{1}{s}\big(  \mathds{1}_{s \leq c_d} - \mathds{1}_{s \leq c_d |z|}\big) \; \mathrm{d}s.
\end{align*}
By \citet[Theorem 1]{Frerick2024-vh}, see the discussion of consequences on p. 694, and the choice of $c_d$, the first integral vanishes. Thus we obtain the claimed equality
\begin{equation*}
       \int_{\mathbb{R}^d} \frac{\cos(\langle u,z \rangle)-\mathds{1}_{|u|\leq c_d}  }{|u|^d}\; \mathrm{d}u = \omega_{d-1}\int_0^{\infty} \frac{1}{s}\big(  \mathds{1}_{s \leq c_d} - \mathds{1}_{s \leq c_d |z|}\big) \; \mathrm{d}s = - \omega_{d-1} \log|z|.
\end{equation*}
The case $\gamma \in (d,d+2)$ corresponds to the equivalence of the Fourier score and the energy score pointed out in \cite{gneitingRaftery2007}.
\end{proof}
\subsection{Proof of the lower bound}

	The proof builds on the classical approach of a nonparametric lower bound as in \citet[Theorem 2.7]{tsybakov2009} with a construction of alternatives similar to \citet[Theorem 4.1]{li2022minimax}. Choose a function $\psi \in C_c^{\infty}((0,1))$ such that $\int \psi(x)\; \mathrm{d}x = 0$, $\int x\psi(x)\; \mathrm{d}x = 0$, $\int \psi^2(x)\; \mathrm{d}x = 1$,  $\|\psi\|_{\infty}< \infty$, and $\int_{\R}|u|^{-\gamma}|\mathcal F \psi(u)|^2\d u< \infty$. Write $[k]=\{1,\dots,k\}$ for $k\in\mathbb N$.    
    Let $r,m \in \mathbb{N}$ and define the density of a disturbed ground distribution via
	\begin{equation*}
		p_{Y | X}^{\Delta}(y | x)=F_0(y)+\rho\sum_{\bar{i}} \sum_{\bar{j}} \Delta_{\bar{i}, \bar{j}} \prod_{k\in[d_{\mathrm{y}}]} \psi_{i_k, r}(y_k) \prod_{k\in[d_{\mathrm{x}}]} \psi_{j_k, m}(x_k),
	\end{equation*}
	where we sum over all $\bar{i}=(i_1,\dots,d_{\mathrm{y}})\in \{1,...,r\}^{d_{\mathrm{y}}}$ and $\bar{j}=(j_1,\dots,j_{d_{\mathrm{x}}}) \in \{1,...,m\}^{d_{\mathrm{x}}}$, $\Delta_{\bar{i}, \bar{j}} \in\{ \pm 1\}$, $\rho>0$ and
	\begin{equation}
		\begin{aligned}
			\psi_{i_k, r}(y_k) & = \sqrt{r} \psi\left(r y_k-i_k+1\right), \\
			\psi_{j_k, m}(x_k) & =  \psi\left(m x_k-j_k+1\right),\\
            F_0(y) & = \prod_{\ell  = 1}^{d_{\mathrm{y}}}\frac{1-\cos(x)}{\pi x^2}.
		\end{aligned}
	\end{equation}
    The choice of $F_0$ is the same as in \citet[Section 2.4.6]{Meister2009}, but extended to the $d_{\mathrm{y}}$-dimensional setting.\newline

	First, we show that the functions $	p_{Y | X}^{\Delta}$ belong to the class $\mathcal{P}^{\operatorname{reg}}_{\alpha,\beta}$.
	\begin{lemma}\label{thm:eigenschaften_pDelta}$ $
		\begin{enumerate}
			\item[(i)] Let $F_0^{\min} =\inf_{y \in [0,1]^{d_{\mathrm{y}}}}F_0(y)$. Then $F_0^{\min}>0$. Further, if $\rho r^{d_{\mathrm{y}}/2} \|\psi\|_{\infty}^{d_{\mathrm{y}} + d_{\mathrm{x}}}\le\frac{F_0^{\min}}{2}$, then $p_{Y | X}^{\Delta}(\cdot|x)$ is a density and $p_{Y | X}^{\Delta}(y|x) \geq \frac{F_0^{\min}}{2}$ for all $y, x \in \operatorname{supp}(p_{Y | X}^{\Delta}(\cdot|x) - p_{Y | X}^{\Delta^{\prime}}(\cdot|x))$.
			\item[(ii)] For $r \geq 1$ we have $p_{Y | X}^{\Delta}(\cdot|x) \in \mathcal{H}^{\beta}(\Gamma)$ where $\Gamma =C( 1 + \rho r^{\beta + d_{\mathrm{y}}/2})$ for some sufficiently large $C>0$.
			\item[(iii)] Let $\varphi^{\Delta}_x$ be the characteristic function of $p_{Y | X}^{\Delta}(\cdot|x)$. Then all partial derivatives $\partial^{\nu}_x \varphi_x^\Delta$ exist for any multi-index $\nu\in\mathbb N^{d_{\mathrm{x}}}$ and for all $|\nu| = \lfloor\alpha\rfloor$
			\begin{equation*}
			\sup _{x, x^{\prime} \in \mathcal{X}, x \neq x^{\prime}} \frac{\left\|\partial_x^{\nu}  \varphi^{\Delta}_x -\partial_x^{\nu} \varphi^{\Delta}_{x^{\prime}}\right\|_\gamma}{\left|x-x^{\prime}\right|^{\alpha-\lfloor\alpha\rfloor}} \leq L=C\rho m^{ \alpha}r^{d_{\mathrm{y}}/2 - \gamma/2}
		\end{equation*}
        for some sufficiently large universal constant $C>0$.
        \end{enumerate}
	\end{lemma}
    Together with a fixed density $p_X$ of the covariables $X$, the conditional densities $p_{Y|X}^\Delta$ determine the joint probability distributions $\mathbb P_{X,Y}^\Delta$ via the density $(x,y)\mapsto p_X(x)p_{Y|X}^\Delta(y|x)$. 
	Next, we will bound the Kullback-Leibler divergence between $\mathbb P_{X,Y}^\Delta$ and $\mathbb P_{X,Y}^{\Delta'}$ for two different vectors $\Delta,\Delta'\in\{\pm1\}^{d_{\mathrm{x}}+d_{\mathrm{y}}}$.
	
	\begin{lemma}\label{thm:KL_Bound}
		Under the condition of  \Cref{thm:eigenschaften_pDelta}(i) we have
	      $\operatorname{KL}\big(\mathbb P_{X,Y}^{\Delta}\ |\ \mathbb P_{X,Y}^{\Delta'}\big) \lesssim \rho^2r^{d_{\mathrm{y}}}.$
	\end{lemma}
	As a last ingredient we show that there is a set of hypotheses large enough. For ease of notation, we identify a distribution with its density.
	\begin{lemma}\label{thm:lower_bound_fourier}
		There is a set $T$ of densities $p^{\Delta}_{Y|X}$ such that $|T|\geq 2^{r^{d_{\mathrm{y}}} m^{d_{\mathrm{x}}}/8}$ with $d_H\left(\Delta, \Delta^{\prime}\right) \geq r^{d_{\mathrm{y}}} m^{d_{\mathrm{x}}} / 8$, where $d_H$ is the Hamming distance, and 
		\begin{equation*}
		\E_X\big[d_{\FS,\gamma}(p^\Delta_{Y|X},p^{\Delta'}_{Y|X})\big] \gtrsim r^{d_{\mathrm{y}}-\gamma}\rho^{2}
	\end{equation*}
		for every $p_{Y | X}^{\Delta}, p_{Y | X}^{\Delta^{\prime}}\in T$ with $\Delta \neq \Delta^{\prime}$.
	\end{lemma} 
    
    \begin{proof}[Proof of \Cref{thm:cond_denstiy_estimation_lower_bound}]
    In the following, let $T$ be a set as constructed in \Cref{thm:lower_bound_fourier}. According to Lemma~\ref{thm:eigenschaften_pDelta} $T$ is a subset of $\mathcal P^{\operatorname{reg}}_{\alpha,\beta}(\Gamma,L)$ if
    \begin{equation}\label{eq:rho1}
      \rho r^{d_{\mathrm{y}}/2}<c,\qquad \rho r^{d_{\mathrm{y}}/2+\beta}<c,\qquad\text{and}\qquad \rho m^\alpha r^{d_{\mathrm{y}}/2-\gamma/2}<c,
    \end{equation}
    for some sufficiently small constant $c$. Let $(\mathbb P_{X,Y}^{\Delta})^{\otimes n}$ denote the product measure corresponding to the $n$ independent $\mathbb P_{X,Y}^{\Delta}$-distributed samples. Lemma~\ref{thm:KL_Bound} and Lemma~\ref{thm:lower_bound_fourier} yield
	\begin{equation*}
		\operatorname{KL}\big((\mathbb P_{X,Y}^{\Delta})^{\otimes n}\ |\ (\mathbb P_{X,Y}^{\Delta'})^{\otimes n}\big) = n \operatorname{KL}\big(\mathbb P_{X,Y}^{\Delta}\ |\ \mathbb P_{X,Y}^{\Delta'}\big)  \lesssim n\rho^2 r^{d_{\mathrm{y}}} \lesssim \log(|T|),
	\end{equation*}
    if
	\begin{equation}\label{eq:rho2}
		n\rho^2 r^{d_{\mathrm{y}}} \lesssim r^{d_{\mathrm{y}}} m^{d_{\mathrm{x}}} \quad \text{or equivalently} \quad \rho \lesssim n^{-\frac{1}{2}} m^{d_{\mathrm{x}}/2}.
	\end{equation}
    In view of \eqref{eq:rho1} and \eqref{eq:rho2} we choose
    \[
      \rho=c\min \big(n^{-1/2} m^{d_{\mathrm{x}}/2}, r^{-d_{\mathrm{y}}/2 -\beta}, m^{-\alpha}r^{-d_{\mathrm{y}}/2+\gamma/2 }\big)
    \]
    with $c$ sufficiently small.
    Then, \citet[Theorem 2.7]{tsybakov2009} implies for $r \geq 1$
	\begin{align*}
		\inf_{\hat{\mathbb P}_{Y|X}} \sup_{\mathbb P_{Y|X} \in \mathcal{P}^{\operatorname{reg}}_{\alpha,\beta}(\Gamma,L)}& \mathbb{E}_X\big[d_{\FS,\gamma}(\hat{\mathbb P}_{Y|X},\mathbb P_{Y|X})\Big] \\&\gtrsim  r^{d_{\mathrm{y}}-\gamma} \rho^2
		  = c\min  \big( r^{d_{\mathrm{y}}-\gamma}  n^{-1} m^{d_{\mathrm{x}}},r^{-\gamma -2\beta}, m^{-2\alpha}  \big).
	\end{align*}
	If $\gamma \geq d_{\mathrm{y}}$, then we can fix $r = 1$ and choose $m = n^{1/(2 \alpha + d_{\mathrm{x}})}$ to obtain the rate
	\begin{equation*}
		\inf_{\hat{\mathbb P}_{Y|X}} \sup_{\mathbb P_{Y|X} \in \mathcal{P}^{\operatorname{reg}}_{\alpha,\beta}(\Gamma,L)}\mathbb{E}_X\big[d_{\FS,\gamma}(\hat{\mathbb P}_{Y|X},\mathbb P_{Y|X})\Big] \gtrsim n^{- \frac{2}{2+ d_{\mathrm{x}}/\alpha}}.
	\end{equation*}
	In case $\gamma < d_{\mathrm{y}}$, we choose $m = r^{(\gamma + 2\beta)/(2\alpha)}$ and $r = n^{- 1/(2\beta + d_{\mathrm{y}} + d_{\mathrm{x}} (\gamma + 2\beta)/(2 \alpha))}$ such that
	\begin{equation*}
		\inf_{\hat{\mathbb P}_{Y|X}} \sup_{\mathbb P_{Y|X} \in \mathcal{P}^{\operatorname{reg}}_{\alpha,\beta}(\Gamma,L)}\mathbb{E}_X\big[d_{\FS,\gamma}(\hat{\mathbb P}_{Y|X},\mathbb P_{Y|X})\Big] \gtrsim n^{- \frac{2 + \gamma/\beta}{2  + d_{\mathrm{x}}/\alpha + d_{\mathrm{y}}/\beta + d_{\mathrm{x}} \gamma/(2 \alpha \beta)}}.\qedhere
	\end{equation*}
\end{proof}

\subsection{Proof of the upper bound}\label{sec:proofUpperBound}

\begin{proof}[Proof of \Cref{thm:ratelocpoly}]
We first detail out the constants in the good events $\mathcal{E}_{n x}$ and $\mathcal{A}_{nx}$. Since $K^{\mathrm{x}}$ is compactly supported and strictly positive around the origin, there are $R \in (0,1/2),r_{K^{\mathrm{x}}}>0$ with $K(w)\geq \kappa >0$ for all $w \in [-R,R]^{d_{\mathrm{x}}}$ and $\operatorname{supp}(K^{\mathrm{x}})\subset B(0, r_{K^{\mathrm{x}}})$. We set $C_{\mathcal{A}} = p_{\max} \frac{\pi^{d_{\mathrm{x}}/2}}{\Gamma(1+ d_{\mathrm{x}}/2)} r^{d_{\mathrm{x}}}_{K^{\mathrm{x}}}+1$ and $C_{\mathcal{E}}  = \frac{p_{\min}}{2} \kappa c_{\mathcal{Q}}$ with a constant $c_{\mathcal{Q}}$ such that
    \begin{equation*}
  \min_{Q \in \mathcal{Q}}    \inf _{|a|=1} \int_Q(a^{\top} V(w))^2 \; \mathrm{d}w \geq c_{\mathcal{Q}},
    \end{equation*}
    where $\mathcal Q$ is the set of all sets $Q$ with 
    \begin{equation*}
        Q = \prod_{i = 1}^{d_{\mathrm{x}}}I_i, \quad \text{where} \quad I_i \in \{(-R, 0), (R,0) \}.
    \end{equation*}
To bound the estimation error of $\hat{\mathbb P}_{Y|X}$, we rewrite the Fourier transformation of \eqref{eq:local_polynomial_estimator} as \begin{equation}\label{eq:weights}
	\hat{\varphi}_{x}(u)\coloneqq\begin{cases}\mathcal{F} K^{\mathrm{y}}\left(h_{\mathrm{y}} u\right) \sum_{i=1}^n w_i^{(\ell)}(x) e^{i\left\langle u, Y_i\right\rangle}, & \text { on } \mathcal{E}_{n x} \cap \mathcal{A}_{nx}, \\ e^{-|u|^2 / 2}, & \text { otherwise, }\end{cases}
\end{equation}
with
\begin{equation*}
    w_{i}^{(\ell)}(x)\coloneqq e_1^{\top} B_{nx}^{-1} K^{\mathrm{x}}\left(\frac{X_i-x}{h}\right)V\left(\frac{X_i-x}{h}\right).
\end{equation*} 
Further, let $\varphi_x(u) \coloneqq \mathbb{E}_{Y|X=x}[e^{\mathrm{i}\langle u,Y \rangle}]$ be the true characteristic function of the conditional distribution. 
 Then
\begin{align}
    \mathbb{E}_{\bar{X}_1}\big[d_{\FS,\gamma}(\hat{\mathbb P}_{Y|X},\mathbb P_{Y|X})\big]
    &=\mathbb{E}_{\bar{X}_1}\Big[\int \frac{|	\hat{\varphi}_{\bar{X}_1}(u) - \varphi_{\bar{X}_1}(u) |^2}{|u|^{\gamma}}\; \mathrm{d}u\Big]\notag\\
    &= \mathbb{E}_{\bar{X}_1}\Big[\int \frac{|	\hat{\varphi}_{\bar{X}_1}(u) - \varphi_{\bar{X}_1}(u) |^2}{|u|^{\gamma}}\; \mathrm{d}u\mathds{1}_{\mathcal{E}_{n \bar{X}_1} \cap \mathcal{A}_{n\bar{X}_1}}\Big]\label{eq:upperboundDecomp1}\\ 
    & \quad +  \mathbb{E}_{\bar{X}_1}\Big[\int \frac{|	\hat{\varphi}_{\bar{X}_1}(u) - \varphi_{\bar{X}_1}(u) |^2}{|u|^{\gamma}}\; \mathrm{d}u\mathds{1}_{(\mathcal{E}_{n \bar{X}_1} \cap \mathcal{A}_{n\bar{X}_1})^{c}}\Big]. \notag
\end{align}
The second term corresponds to the fallback-option. 
First, we show that if $\gamma \in [0, d_{\mathrm{y}} +2)$, then the inner integral in the fallback-option is uniformly bounded.
\begin{lemma}\label{thm:bounded_fallback}
    On the event $(\mathcal{A}_{nx} \cap \mathcal{E}_{nx})^{c}$, there exists a constant $C>0$ such that for every $x$
    \begin{equation*}
        \int \frac{|	\hat{\varphi}_{x}(u) - \varphi_{x}(u) |^2}{|u|^{\gamma}}\; \mathrm{d}u \leq C < \infty.
    \end{equation*}
\end{lemma}
Due to \Cref{thm:bounded_fallback} we can bound
\begin{equation*}
     \mathbb{E}_{\bar{X}_1}\Big[\int \frac{|	\hat{\varphi}_{\bar{X}_1}(u) - \varphi_{\bar{X}_1}(u) |^2}{|u|^{\gamma}}\; \mathrm{d}u\mathds{1}_{(\mathcal{A}_{nx} \cap \mathcal{E}_{nx})^{c}}\Big] \lesssim \mathbb{P}((\mathcal{A}_{nx} \cap \mathcal{E}_{nx})^{c}).
\end{equation*}
As a first step, we are going to bound $\mathbb{P}((\mathcal{A}_{nx} \cap \mathcal{E}_{nx})^c)$.
\begin{lemma}\label{thm:high_prob_event_E}
    We have
    \begin{equation*}
         \mathbb{P}\big( \lambda_{\min}(B_{nx} )< C_{\mathcal{E}} nh_{\mathrm{x}}^{d_{\mathrm{x}}}\big)\leq \binom{d_{\mathrm{x}} + \ell}{\ell} \exp\Big(-  C_{\mathcal{E}}^{\prime} nh_{\mathrm{x}}^{d_{\mathrm{x}}}\Big),
    \end{equation*} where $C_{\mathcal{E}}^{\prime} = \frac{1-\log(2)}{\|K^{\mathrm{x}}\|_{\infty}\sup_{u \in \operatorname{supp}(K^{\mathrm{x}})}|V(u)|^2} C_{\mathcal{E}}$ and for $N_x = \sum_{i =1}^n \mathds{1}\Big\{K_{X}\Big( \frac{X_i-x}{h_{\mathrm{x}}}\Big)>0 \Big\}$
    \begin{equation*}
        \mathbb{P}\left(N_x > C_{\mathcal{A}} n h_{\mathrm{x}}^{d_{\mathrm{x}}}\right) \leq \exp\Big(- \frac{1}{2 C_{\mathcal{A}}} nh_{\mathrm{x}}^{d_{\mathrm{x}}}\Big).
    \end{equation*}
\end{lemma}
We can conclude, using a union bound argument, that there exists a $c >0 $ such that
\begin{equation}\label{eq:proofRatePhi}
      \mathbb{E}_{\bar{X}_1}\Big[\int \frac{|	\hat{\varphi}_{\bar{X}_1}(u) - \varphi_{\bar{X}_1}(u) |^2}{|u|^{\gamma}}\; \mathrm{d}u\mathds{1}_{(\mathcal{E}_{n \bar{X}_1} \cap \mathcal{A}_{n\bar{X}_1})^{c}}\Big] \lesssim \exp(- cnh_{\mathrm{x}}^{d_{\mathrm{x}}}).
\end{equation}
 We will verify the constraint $nh_{\mathrm{x}}^{d_{\mathrm{x}}}\overset{n \rightarrow \infty}{\longrightarrow} \infty$ when choosing the bandwidths. For the rest of the proof, we assume that we are on the event $\mathcal{E}_{nx}\cap \mathcal{A}_{nx}$. 
\begin{lemma}\label{thm:weights_Lemma}
    On $ \mathcal{E}_{nx}\cap \mathcal{A}_{nx}$, we have
    \begin{enumerate}
    \item[(i)] $B_{nx}$ is invertible,
        \item[(ii)] $\sum_{i = 1}^n |w_i^{(\ell)} (x)|^2 \lesssim \frac{1}{n h_{\mathrm{x}}^{d_{\mathrm{x}}}}$,
        \item[(iii)] $\sum_{i=1}^n\left|w_i^{(\ell)}(x)\right| \lesssim 1$.
    \end{enumerate}
\end{lemma}
In order to bound the first term of the right-hand side of \eqref{eq:upperboundDecomp1} we start by composing the difference between the characteristic functions in the following way:
	\begin{align}
		\hat{\varphi}_{x}(u) - \varphi_x(u) & = \sum_{i = 1}^{n} w^{(\ell)}_i(x) ( \mathcal{F} K^{\text y}(h_{\mathrm{y}}u)e^{\mathrm{i}\langle u,Y_{i}\rangle} -1 )\notag \\
		& = \mathcal{F} K^{\text y}(h_{\mathrm{y}}u) \sum_{i = 1}^{n} w^{(\ell)}_i(x)(e^{\mathrm{i}\langle u,Y_i \rangle} - \varphi_{X_i}(u)) \label{error_decomp_NW_1}\\
		& \quad +   \mathcal{F} K^{\text y}(h_{\mathrm{y}}u) \sum_{i = 1}^{n}  w^{(\ell)}_i(x)(\varphi_{X_i}(u)- \varphi_{x}(u))\label{error_decomp_NW_2}\\
		& \quad + \sum_{i = 1}^{n}  w^{(\ell)}_i(x)( \mathcal{F} K^{\text y}(h_{\mathrm{y}}u) \varphi_{x}(u) - \varphi_{x}(u)).\label{error_decomp_NW_3}
	\end{align}
The estimation errors corresponding to each of these three terms will be treated separately. 

For the first term \eqref{error_decomp_NW_1}, we integrate over $\frac{1}{|u|^{\gamma}}$ and take the expectation with respect to $(X_i, Y_i)$ and $(\bar{X}_1)$ to obtain

		\begin{align*}
		T_1&:=\mathbb{E}_{(X_i, Y_i), \bar{X}_1}\Big[	\int \frac{  |\mathcal{F} K^{\text y}(h_{\mathrm{y}}u) \sum_{i = 1}^{n} w^{(\ell)}_i(\bar{X}_1)(e^{\mathrm{i}\langle u,Y_i \rangle} - \varphi_{X_i}(u))|^2}{|u|^{\gamma}}\; \mathrm{d}u\Big] \\
        & = \int \frac{| \mathcal{F} K^{\text y}(h_{\mathrm{y}}u)|^2}{|u|^{\gamma}} \mathbb{E}_{(X_i, Y_i), \bar{X}_1}\Big[\Big|\sum_{i = 1}^n w^{(\ell)}_i(\bar{X}_1)(e^{\mathrm{i}\langle u, Y_i \rangle} - \varphi_{X_i}(u))\Big|^2\Big]\; \mathrm{d}u\\
		& \leq  \int \frac{| \mathcal{F} K^{\text y}(h_{\mathrm{y}}u)|^2}{|u|^{\gamma}} \mathbb{E}_{X_i} \Big[ \sum_{i = 1}^n \mathbb{E}_{\bar{X}_1}[w^{(\ell)}_i(\bar{X}_1)^2] \mathbb{E}_{Y_i|X_i}\big[|e^{\mathrm{i}\langle u, Y_i \rangle} - \varphi_{X_i}(u)|^2\big]\Big]\; \mathrm{d}u\\
		& =  \int \frac{| \mathcal{F} K^{\text y}(h_{\mathrm{y}}u)|^2}{|u|^{\gamma}} \mathbb{E}_{X_i} \Big[ \sum_{i = 1}^n \mathbb{E}_{\bar{X}_1}[w^{(\ell)}_i(\bar{X}_1)^2] (1-|\varphi_{X_i}(u)|^2)\Big]\; \mathrm{d}u\\
		& = h_{\mathrm{y}}^{\gamma - d_{\mathrm{y}}} \int \frac{| \mathcal{F} K^{\text y}(t)|^2}{|t|^{\gamma}} \mathbb{E}_{X_i} \Big[ \sum_{i = 1}^n \mathbb{E}_{\bar{X}_1}[w^{(\ell)}_i(\bar{X}_1)^2] \Big(1-\Big|\varphi_{X_i}\Big(\frac{t}{h_{\mathrm{y}}}\Big)\Big|^2\Big)\Big]\; \mathrm{d}u\\
		& = h_{\mathrm{y}}^{\gamma - d_{\mathrm{y}}} \int_{|t|<1} \frac{| \mathcal{F} K^{\text y}(t)|^2}{|t|^{\gamma}} \mathbb{E}_{X_i} \Big[ \sum_{i = 1}^n \mathbb{E}_{\bar{X}_1}[w^{(\ell)}_i(\bar{X}_1)^2] \Big(1-\Big|\varphi_{X_i}\Big(\frac{t}{h_{\mathrm{y}}}\Big)\Big|^2\Big)\Big]\; \mathrm{d}u\\
		& \quad + h_{\mathrm{y}}^{\gamma - d_{\mathrm{y}}} \int_{|t|\geq1} \frac{| \mathcal{F} K^{\text y}(t)|^2}{|t|^{\gamma}} \mathbb{E}_{X_i} \Big[ \sum_{i = 1}^n \mathbb{E}_{\bar{X}_1}[w^{(\ell)}_i(\bar{X}_1)^2] \Big(1-\Big|\varphi_{X_i}\Big(\frac{t}{h_{\mathrm{y}}}\Big)\Big|^2\Big)\Big]\; \mathrm{d}u.
	\end{align*} 
	For the last term, we showed in \Cref{thm:weights_Lemma}(ii) that $\sum_{i = 1}^n |w_i^{\ell}(x)|^2 \lesssim \frac{1}{n h_{\mathrm{x}}^{d_{\mathrm{x}}}}$. Thus
 	\begin{align*}
		 h_{\mathrm{y}}^{\gamma - d_{\mathrm{y}}} \int_{|t|\geq1}& \frac{| \mathcal{F} K^{\text y}(t)|^2}{|t|^{\gamma}} \mathbb{E}_{X_i} \Big[ \sum_{i = 1}^n \mathbb{E}_{\bar{X}_1}[w^{(\ell)}_i(\bar{X}_1)^2] \Big(1-\big|\varphi_{X_i}\Big(\frac{t}{h_{\mathrm{y}}}\Big)\Big|^2\Big)\Big]\; \mathrm{d}u \\ &\leq  h_{\mathrm{y}}^{\gamma - d_{\mathrm{y}}} \int_{|t|\geq1} | \mathcal{F} K^{\text y}(t)|^2 \mathbb{E}_{X_i}\Big[\sum_{i = 1}^n   \mathbb{E}_{\bar{X}_1}[w^{(\ell)}_i(\bar{X}_1)^2]\Big]\; \mathrm{d}u\\
		 & \lesssim h_{\mathrm{y}}^{\gamma - d_{\mathrm{y}}} n^{-1} h_{\mathrm{x}}^{-d_{\mathrm{x}}}.
	\end{align*}
	For the first term, we start with the case $\gamma < d_{\mathrm{y}}$. Then, analogously to the last term, we obtain
	\begin{equation*}
		h_{\mathrm{y}}^{\gamma - d_{\mathrm{y}}} \int_{|t|<1} \frac{| \mathcal{F} K^{\text y}(t)|^2}{|t|^{\gamma}} \mathbb{E}_{X_i} \Big[ \sum_{i = 1}^n \mathbb{E}_{\bar{X}_1}[w^{(\ell)}_i(\bar{X}_1)^2] (1-\Big|\varphi_{X_i}\Big(\frac{t}{h_{\mathrm{y}}}\Big)\Big|^2)\Big]\; \mathrm{d}u \lesssim h_{\mathrm{y}}^{\gamma - d_{\mathrm{y}}} n^{-1} h_{\mathrm{x}}^{-d_{\mathrm{x}}}.
	\end{equation*}
	For $\gamma \in (d_{\mathrm{y}}, d_{\mathrm{y}} +2)$, we use \citet[Lemma 1]{szekely2005}: 
	For $0<\alpha<2$ there is a constant  $C(d_{\mathrm{y}}, \alpha)>0$ depending only on $d$ and $\alpha$ such that for all $y \in \mathbb{R}^{d_{\mathrm{y}}}$
		\begin{equation*}
		\int_{\mathbb R^{d_{\mathrm{y}}}} \frac{1-\cos (t, y)}{|t|^{d_{\mathrm{y}}+\alpha}}\; \mathrm{d} t=C(d_{\mathrm{y}}, \alpha)|y|^\alpha.
	\end{equation*}
	Since additionally 
	\begin{equation*}
		|\varphi_{X_i}(u)|^2 = \mathbb{E}_{Y_i|X_i}[\cos(u, Y_i-Y_i^{\prime})],
	\end{equation*}
	where $Y_i, Y_i^{\prime}$ are conditionally independent, we obtain
		\begin{align*}
		h_{\mathrm{y}}^{\gamma - d_{\mathrm{y}}}  \int_{|t|<1}& \frac{| \mathcal{F} K^{\text y}(t)|^2}{|t|^{\gamma}} \mathbb{E}_{X_i} \Big[ \sum_{i = 1}^n \mathbb{E}_{\bar{X}_1}[w^{(\ell)}_i(\bar{X}_1)^2] \Big(1-\Big|\varphi_{X_i}\Big(\frac{t}{h_{\mathrm{y}}}\Big)\Big|^2\Big)\Big]\; \mathrm{d}u\\
		& \le \|K^{\text y}\|_{L^1} 	h_{\mathrm{y}}^{\gamma - d_{\mathrm{y}}} \mathbb{E}_{X_i} \Big[ \sum_{i = 1}^n \mathbb{E}_{\bar{X}_1}[w^{(\ell)}_i(\bar{X}_1)^2]\mathbb{E}_{Y_i|X_i}\Big[ \int_{|t|<1} \frac{1- \cos( \langle \frac{t}{h_{\mathrm{y}}}, Y_i - Y_i^{\prime} \rangle) }{|t|^{\gamma}}\; \mathrm{d}t\Big] \Big]\\
		& \lesssim  \mathbb{E}_{X_i} \Big[ \sum_{i = 1}^n \mathbb{E}_{\bar{X}_1}[w^{(\ell)}_i(\bar{X}_1)^2]\mathbb{E}_{Y_i|X_i}\Big[ \int \frac{1- \cos( \langle u, Y_i - Y_i^{\prime} \rangle) }{|u|^{\gamma}}\; \mathrm{d}u\Big] \Big]\\
		& \lesssim  \mathbb{E}_{X_i} \Big[ \sum_{i = 1}^n \mathbb{E}_{\bar{X}_1}[w^{(\ell)}_i(\bar{X}_1)^2]\mathbb{E}_{Y_i|X_i}\Big[ | Y_i - Y_i^{\prime}|^{\gamma -d_{\mathrm{y}}} \Big] \Big]\\
		& \lesssim n^{-1} h_{\mathrm{x}}^{-d_{\mathrm{x}}}.
	\end{align*}
	In the last inequality we used the assumption that the conditional expectation is bounded. 
	Finally, if $\gamma = d_{\mathrm{y}}$, we use that for $y \in \mathbb{R}^{d_{\mathrm{y}}} $
	\begin{align*}
		 \int_{|t|< 1} \frac{1- \cos( \langle \frac{t}{h_{\mathrm{y}}}, y \rangle) }{|t|^{\gamma}}\; \mathrm{d}t & = h_{\mathrm{y}}^{d_{\mathrm{y}} - \gamma } \int_{|u |< h_{\mathrm{y}}^{-1}} \frac{1- \cos( \langle u, y \rangle) }{|u|^{\gamma}}\; \mathrm{d}u \\
		 & =  h_{\mathrm{y}}^{d_{\mathrm{y}} - \gamma } \int_{|u |<|y|^{-1}} \frac{1- \cos( \langle u, y \rangle) }{|u|^{\gamma}}\; \mathrm{d}u\\ & \quad  + h_{\mathrm{y}}^{d_{\mathrm{y}} - \gamma } \int_{|y|^{-1}\leq|u |< h_{\mathrm{y}}^{-1}} \frac{1- \cos( \langle u, y \rangle) }{|u|^{\gamma}}\; \mathrm{d}u.
	\end{align*}
	If either of the domains is empty, we set the integral to $0$. Further, if $y = 0$, then both integrals are $0$. Thus let $y \neq 0$. Then for the first integral, we can use that $1- \cos( \langle u, y \rangle)\leq  \frac{ \langle u, y \rangle^2}{2}  \leq \frac{1}{2} |u|^2|y|^2$. Thus, using $d_{\mathrm{y}}$-dimensional polar coordinates
	\begin{equation*}
		\int_{|u |<|y|^{-1}} \frac{1- \cos( \langle u, y \rangle) }{|u|^{\gamma}}\; \mathrm{d}u \lesssim |y|^2 \int_{0}^{|y|^{-1}} r^{2-d}r^{d-1}\; \mathrm{d}r = \frac{1}{2}.
	\end{equation*}
	If the second integral is nonzero, which implies $|y|> h_{\mathrm{y}}$, we obtain again by $d_{\mathrm{y}}$-dimensional polar coordinates
	\begin{equation*}
		\int_{|y|^{-1}\leq|u |< h_{\mathrm{y}}^{-1}} \frac{1- \cos( \langle u, y \rangle) }{|u|^{\gamma}}\; \mathrm{d}u \leq 2 \int_{|y|^{-1}\leq|u |< h_{\mathrm{y}}^{-1}} \frac{1 }{|u|^{\gamma}}\; \mathrm{d}u \lesssim \int_{|y|^{-1}}^{h_{\mathrm{y}}^{-1}} r^{d-1} r^{-d}\; \mathrm{d}r= \log\Big(\frac{|y|}{h_{\mathrm{y}}}\Big).
	\end{equation*}
  
	Using the concavity of the logarithm and Jensen's inequality, we obtain the following bound in case $\gamma = d_{\mathrm{y}}$
	\begin{equation*}
			h_{\mathrm{y}}^{\gamma - d_{\mathrm{y}}}  \int_{|t|<1} \frac{| \mathcal{F} K(^{\text y}t)|^2}{|t|^{\gamma}} \mathbb{E}_{X_i} \Big[ \sum_{i = 1}^n \mathbb{E}_{\bar{X}_1}[w^{(\ell)}_i(\bar{X}_1)^2] \Big(1-\Big|\varphi_{X_i}\Big(\frac{t}{h_{\mathrm{y}}}\Big)\Big|^2\Big)\Big]\; \mathrm{d}u \lesssim n^{-1} h_{\mathrm{x}}^{-d_{\mathrm{x}}} (1 + \log(h_{\mathrm{y}}^{-1})).
	\end{equation*}
Thus, the bound for the first term is given by
	\begin{equation*}
		T_1 \lesssim \begin{cases}h_{\mathrm{y}}^{\gamma - d_{\mathrm{y}}}n^{-1}h_{\mathrm{x}}^{-d_{\mathrm{x}}}, & \gamma < d_{\mathrm{y}}, \\
			n^{-1}h_{\mathrm{x}}^{-d_{\mathrm{x}}} \log(h_{\mathrm{y}}^{-1}), & \gamma = d_{\mathrm{y}}, \\
		n^{-1}h_{\mathrm{x}}^{-d_{\mathrm{x}}}, & \gamma > d_{\mathrm{y}}.	
			\end{cases}
	\end{equation*}
For the second term \eqref{error_decomp_NW_2}, we apply the multivariate version of Taylor's theorem pointwise around $x$ to $\varphi_{X_i}(u)$. This gives for a $\theta_i \in [0,1]$ depending on $u, x, X_i$
    \begin{equation*}
      \varphi_{X_i}(u) = \sum_{|\nu| \leq \lfloor\alpha\rfloor } \frac{(X_i -x)^{\nu}}{\nu!}\partial_x^{\nu} \varphi_{x}(u) + \sum_{|\nu| = \lfloor\alpha\rfloor} \frac{(X_i -x)^{\nu}}{\nu!} (\partial_x^{\nu} \varphi_{x+ \theta_i (X_i -x)}(u) - \partial_x^{\nu} \varphi_{x}(u)).
    \end{equation*}
Therefore, we obtain
\begin{align*}
    \sum_{i = 1}^n w_i^{(\ell)}(x) \varphi_{X_i}(u) - \varphi_x(u) & = \sum_{1 \leq |\nu| \leq \lfloor\alpha\rfloor } \frac{\partial_x^{\nu} \varphi_{x}(u)}{\nu!} \sum_{i = 1}^nw_i^{\ell}(x)(X_i -x)^{\nu}\\ & \quad +  \sum_{i = 1}^n w^{\ell}_i(x)\sum_{|\nu| = \lfloor\alpha\rfloor} \frac{(X_i -x)^{\nu}}{\nu!} (\partial_x^{\nu} \varphi_{x+ \theta_i (X_i -x)}(u) - \partial_x^{\nu} \varphi_{x}(u)).
\end{align*}
The first term on the right side vanishes by standard properties of the weights of the local polynomial estimator \citep{tsybakov2009, schmidt2024generative}, which are gathered in the following lemma.

\begin{lemma}\label{thm:polynom_recovery}
    Let $x, X_1, \ldots, X_n \in \mathbb{R}^{d_{\mathrm{x}}}$. If the matrix $B_{nx}$ is invertible and $w_i^{(\ell)}(x)$ denote the weights from \eqref{eq:weights}, then, for any $\ell$-th degree polynomial $q(x)=\sum_{0 \leq|\nu| \leq \ell} a_{\nu} x^{\nu}$, with real coefficients $a_\nu$, we have
$$
\sum_{i=1}^n q\left(X_i\right) w_i^{(\ell)}(x)=q(x) .
$$
In particular, if $x$ is a root of $q$, then $\sum_{i=1}^n q\left(X_i\right) w_i^{(\ell)}(x)=0$.
\end{lemma}
We note that the proof of \cite{schmidt2024generative} needs to be adapted to the $d_{\mathrm{y}}$-variate setting, the smoothing in the target and the general kernel $K^{\mathrm{x}}$. However, all steps in the cited proof hold straightforwardly with these adaptions.

    For ease of notation, we define
    \begin{equation*}
        R_i(x, u) = \sum_{|\nu| = \lfloor\alpha\rfloor} \frac{(X_i -x)^{\nu}}{\nu!} (\partial_x^{\nu} \varphi_{x+ \theta_i (X_i -x)}(u) - \partial_x^{\nu} \varphi_{x}(u)).
    \end{equation*}
    We obtain for the integrated version of \eqref{error_decomp_NW_2}
	\begin{align*}
		T_2&:=\int \frac{|\mathcal{F}K^{\text y}(h_{\mathrm{y}}u)\sum_{i = 1}^{n} w^{(\ell)}_i(x)(\varphi_{X_i}(u) - \varphi_x(u)) |^2}{|u|^{\gamma}}\; \mathrm{d}u\\& = 	\int \frac{|\sum_{i = 1}^n \mathcal{F}K^{\text y}(h_{\mathrm{y}}u) w^{\ell}_i(x)R_i(x, u)|^2}{|u|^{\gamma}}\; \mathrm{d}u\\
        & = \Big\| \sum_{i = 1}^n w^{\ell}_i(x)\mathcal{F}K^{\text y}(h_{\mathrm{y}} \cdot )R_i(x, \cdot)\Big\|^2_{\gamma}\\
        & \leq \Big( \sum_{i = 1}^n |w^{\ell}_i(x)|\|\mathcal{F}K^{\text y}(h_{\mathrm{y}} \cdot )R_i(x, \cdot)\|_{\gamma} \Big)^2\\
        & \leq \|\mathcal{F}K^{\text y}\|^2_{\infty}\Big( \sum_{i = 1}^n |w^{\ell}_i(x)|\|R_i(x, \cdot)\|_{\gamma} \Big)^2
	\end{align*}
    with $\|\mathcal{F}K^{\text y}\|_{\infty}\le \|K^{\text y}\|_{L^1}$.  Furthermore, we have by the Hölder assumption \eqref{eq:hoelder_assumption} and a crude bound on the multiindex exponent that 
    \begin{equation*}
        \Big\|R_i(x, \cdot)\Big\|_{\gamma} \leq \sum_{|\nu| = \lfloor\alpha\rfloor }\frac{|X_i-x|^{\nu}}{\nu!}\big\| \partial_x^{\nu} \varphi_{x+ \theta_i (X_i -x)} - \partial_x^{\nu} \varphi_{x}\big\|_{\gamma} \lesssim |X_i-x|^{\alpha}. 
    \end{equation*}
    Since $K^{\mathrm{x}}$ has bounded support, we conclude that $|w^{\ell}_i(x)||X_i-x|^{\alpha} \leq |w^{\ell}_i(x)|h_{\mathrm{x}}^{\alpha}$ and by \Cref{thm:weights_Lemma}(iii) $ \sum_{i = 1}^n |w^{\ell}_i(x)|$ is bounded. Therefore, we conclude
    \begin{equation*}
        T_2\lesssim \Big( \sum_{i = 1}^n |w^{\ell}_i(x)|\|R_i(x, \cdot)\|_{\gamma} \Big)^2 
        \lesssim   \Big( \sum_{i = 1}^n |w^{\ell}_i(x)||X_i-x|^{\alpha}\Big)^2 \lesssim  h_{\mathrm{x}}^{2 \alpha}.
    \end{equation*}  
	For the third term \eqref{error_decomp_NW_3}, we obtain for every $x \in \mathbb{R}^{d_{\mathrm{x}}}$
	\begin{align*}
		T_3&:=\int  \frac{|(\mathcal{F}K^{\text y}(h_{\mathrm{y}}u)-1) \varphi_{x}(u)|^2}{|u|^{\gamma}}\; \mathrm{d}u \\
        & = \int \frac{|\mathcal{F}K^{\text y}(h_{\mathrm{y}}u)-1|^2}{|u|^{\gamma}} \frac{|\varphi_{x}(u)|^2 (1+|u|^2)^\beta}{(1+|u|^2)^\beta}\; \mathrm{d}u \\
		& \leq \Gamma \sup_{u \in \mathbb{R} \setminus \{0\}} |(\mathcal{F} K^{\text y}(h_{\mathrm{y}}u)-1) |^2 |u|^{- \gamma}(1+|u|^2)^{-\beta}\\
		& =  \Gamma h_{\mathrm{y}}^{\gamma + 2\beta} \sup_{z/h_{\mathrm{y}} \in \mathbb{R} \setminus \{0\}} |(\mathcal{F} K^{\text y}(z)-1) |^2 |z|^{- \gamma}(h_{\mathrm{y}}^\beta+|z|^2)^{-\beta}\\
		& \leq  \Gamma h_{\mathrm{y}}^{\gamma + 2\beta} \sup_{z\in \mathbb{R} \setminus \{0\}} |(\mathcal{F} K^{\text y}(z)-1) |^2 |z|^{- \gamma -2\beta}.
	\end{align*}
	If $K^{\text y}$ is of order $\lceil \beta+\gamma / 2\rceil$, then $T_3\lesssim \Gamma h_{y}^{\gamma + 2\beta}.$
    
Combining \eqref{eq:proofRatePhi} with the bounds for $T_1,T_2$ and $T_3$, we conclude the claimed upper bound for $\mathbb{E}_{(X_1, Y_1), ... ,(X_n, Y_n), \bar{X}_1}\big[d_{\FS,\gamma}(\hat{\mathbb P}_{Y|X},\mathbb P_{Y|X})\big]$.

\end{proof}

	\bibliography{literatur}

\newpage

\appendix
\section{Continuous version of the \protect\boldmath $\operatorname{FS}_{\gamma}$ family}
\label{sec:smooth_gamma}

\begin{figure}[htbp]
    \centering

    \begin{subfigure}{0.32\textwidth}
        \centering
        \includegraphics[width=\linewidth,  trim={1.5cm 1.5cm 1.2cm 2.5cm},
    clip]{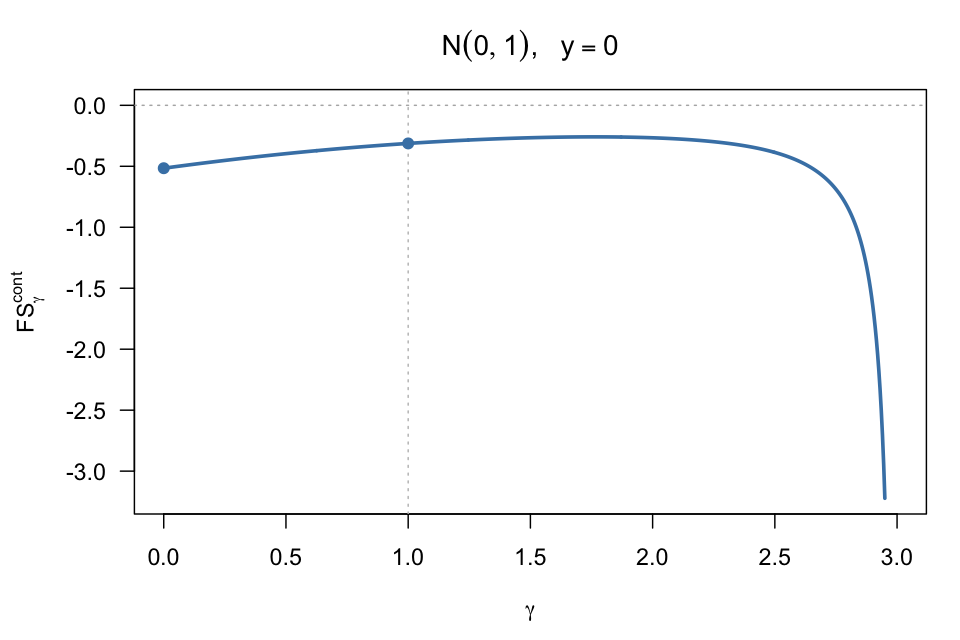}
        \caption{$y = 0$}
        \label{fig:bild1}
    \end{subfigure}
    \hfill
    \begin{subfigure}{0.32\textwidth}
        \centering
        \includegraphics[width=\linewidth,  trim={1.5cm 1.5cm 1.2cm 2.5cm},
    clip]{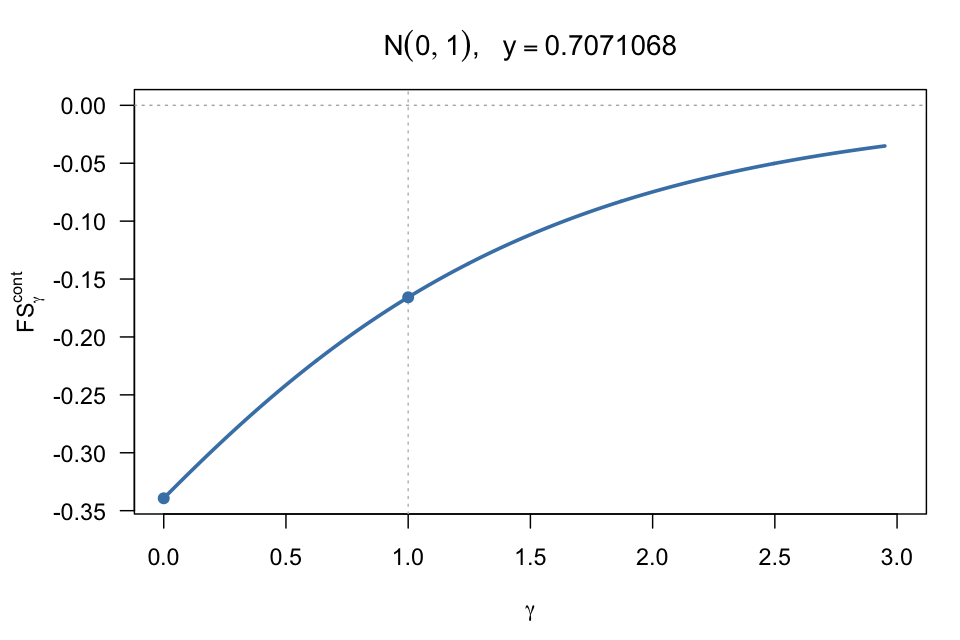}
        \caption{$y = 1/\sqrt{2}$}
        \label{fig:bild2}
    \end{subfigure}
    \hfill
    \begin{subfigure}{0.32\textwidth}
        \centering
        \includegraphics[width=\linewidth,   trim={1.5cm 1.5cm 1.2cm 2.5cm},
    clip]{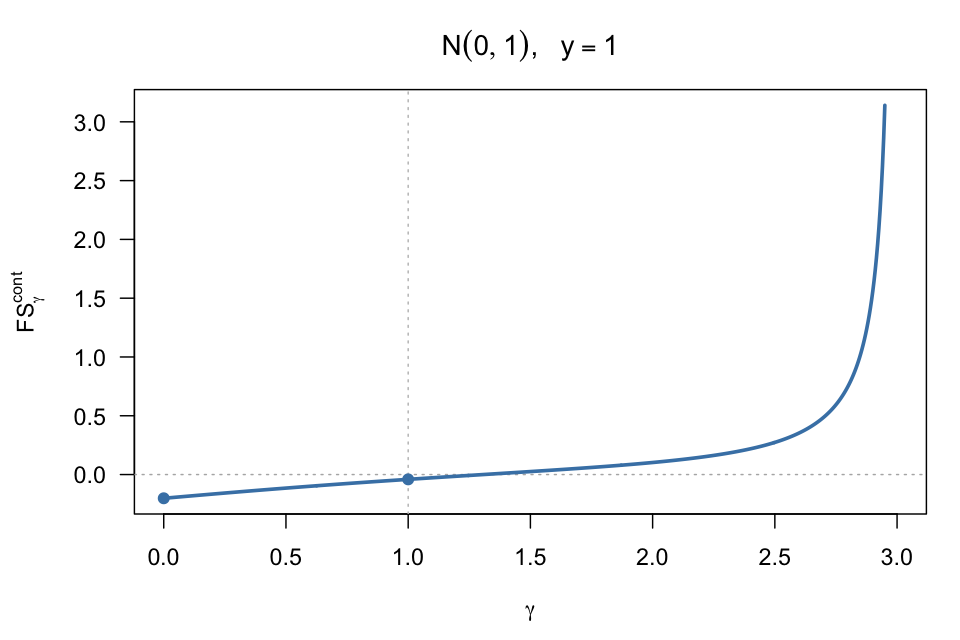}
        \caption{$y = 1$}
        \label{fig:bild3}
    \end{subfigure}

\caption{Plot of $\gamma \mapsto \textrm{FS}^\textrm{cont}_\gamma({\cal N}(0,1),y)$ for $ \gamma \in [0,3)$ with $y \in \{0, 1/\sqrt{2}, 1\}$.  The boundary points $\gamma = 0$ and $\gamma = 1$ are represented by dots.  At $y = 1/\sqrt{2}$ the behaviour in the limit as $\gamma \uparrow 3$ changes.}
    \label{fig:vergleich}
\end{figure}

A continuous representation is given by
\begin{equation*}
\mathrm{FS}^{\mathrm{cont}}_\gamma(\mu, y)= \begin{cases}\frac{|\Gamma(\frac{d-\gamma}{2})|}{2^\gamma \pi^{d / 2} \Gamma(\frac{\gamma}{2})}(2 \mathbb{E}_{Y \sim \mu}[|Y-y|^{\gamma-d}]-\mathbb{E}_{Y, Y^{\prime} \sim \mu}[|Y-Y^{\prime}|^{\gamma-d}]-1), & \gamma \in(d, d+2), \\[0.3cm] \frac{2^{1-d}}{\pi^{d / 2} \Gamma(d / 2)}(2 \mathbb{E}_{Y \sim \mu}[\log |Y-y|]-\mathbb{E}_{Y, Y^{\prime} \sim \mu}[\log |Y-Y^{\prime}|]), & \gamma=d, \\[0.3cm] \frac{|\Gamma(\frac{d-\gamma}{2})|}{2^\gamma \pi^{d / 2} \Gamma(\frac{\gamma}{2})}(\mathbb{E}_{Y, Y^{\prime} \sim \mu}[|Y-Y^{\prime}|^{\gamma-d}]-2 \mathbb{E}_{Y \sim \mu}[|Y-y|^{\gamma-d}]+1), & \gamma \in(0, d), \\[0.3cm]\mathbb{E}_{Y \sim \mu}[p_\mu(Y)]-2 p_\mu(y), & \gamma=0. \end{cases}
\end{equation*}
Evidently, our choice of constants stems from fixing the representation at the lower limit $\gamma = 0$ and then considering the remaining cases.  The derivation of the limit as $\gamma \downarrow 0$ depends on tools from Riesz potentials.  To find the lower and upper limit in $\gamma =d$, the approach of \cite{henze2026logarithmic} can be used.  For an illustration under a standard normal predictive density see Figure \ref{fig:vergleich}.

\section{Further technical details for Sections \ref{sec:relation} and \ref{sec_proofs_conditional}}

\subsection{Upper bound on \protect\boldmath $d_{\mathrm{FS}, 2}$}
\label{sec:upper_bound_Wasserstein}
\begin{lemma}
Let $\mu, \nu$ be probability measures with bounded support and densities in $L^2$. Then 
\begin{equation*}
    \mathsf{W}_1(\mu, \nu)\lesssim d_{\FS,2}(\mu, \nu)^{1/2} \lesssim \mathsf{W}_1(\mu, \nu)^{\frac{2}{d +2}},
\end{equation*}
\end{lemma}
\begin{proof}
    First, we note that for every $u \in \mathbb{R}^{d}$ and every coupling $\pi$ with marginals $\mu$ and $\nu$, 
\begin{equation*}
    |\varphi_{\mu}(u) - \varphi_{\nu}(u) | = \Big|\int e^{\mathrm{i}\langle u, y\rangle} -   e^{\mathrm{i}\langle u, x\rangle} \; \mathrm{d}\pi(x,y)\Big|.
\end{equation*}
Thus, using $e^{\mathrm{i}a} - e^{\mathrm{i}b} = 2 \mathrm{i} e^{\mathrm{i} (a+b)/2} \sin ((a-b)/2)$ for $a, b \in \mathbb{R}$ and $\sin(a) \leq |a|$,
\begin{equation*}
    |\varphi_{\mu}(u) - \varphi_{\nu}(u) | \leq \inf_{\pi \in \Pi} \int | e^{\mathrm{i}\langle u, y \rangle} -   e^{\mathrm{i}\langle u, x\rangle }|\;\mathrm{d}\pi(x,y)\leq |u| \inf_{\pi \in \Pi}  \int|x-y|\;\mathrm{d}\pi(x,y) = |u|\mathsf{W}_1(\mu, \nu), 
\end{equation*}
where $\Pi$ is the set of all couplings with marginals $\mu$ and $\nu$. Further, let $R>0$. Then
\begin{equation*}
    \int_{|u|\leq R} \frac{|\varphi_{\mu}(u) - \varphi_{\nu}(u)|^2}{|u|^{\gamma}}\; \mathrm{d} u \leq \mathsf{W}^2_1(\mu, \nu) \int_{|u|\leq R} |u|^{2 - \gamma}\; \mathrm{d} u \lesssim  \mathsf{W}^2_1(\mu, \nu) R^{d+2- \gamma}.
\end{equation*} Additionally, by Plancherel's theorem, which can be applied since boundedness implies that $p_{\mu}, p_{\nu} \in L^2$,
\begin{equation*}
     \int_{|u|> R} \frac{|\varphi_{\mu}(u) - \varphi_{\nu}(u)|^2}{|u|^{\gamma}}\; \mathrm{d} u \lesssim R^{- \gamma} \int |p_{\mu}(x) - p_{\nu}(x)|^2\; \mathrm{d}x \le 2( \|p_\mu\|^2_{L^2}+\|p_\nu\|^2_{L^2})R^{- \gamma} \lesssim R^{- \gamma}.
\end{equation*}
In case $\mathsf{W}_1(\mu, \nu)\neq 0$, then choosing $R = (\mathsf{W}_1(\mu, \nu))^{- \frac{2}{d +2}}$ leads to
\begin{equation*}
    d_{\mathrm{FS}, \gamma}(\mu, \nu) \lesssim (\mathsf{W}_1(\mu, \nu))^{ \frac{2\gamma}{d +2}}.
\end{equation*}
In case $\mathsf{W}_1(\mu, \nu) = 0$, then $\mu \overset{d}{=} \nu$ and thus $ d_{\mathrm{FS}, \gamma} = 0$, which asserts the inequality in this case. 
\end{proof}

\subsection{Wasserstein-like behavior}
\label{sec:Wasserstein_behavior}
\begin{lemma}
Let $Y$ have a smooth density with compact support on a smooth $m$-dimensional submanifold $\mathcal M\subset\mathbb R^{d}$ and set $Z=Y+\varepsilon$ 
with $\varepsilon$ independent of $Y$ and $0 <\mathbb{E}[|\varepsilon|]=:m_{1,\varepsilon}< \infty$ . Then
\begin{equation*}
     d_{\FS,\gamma}(\mathbb P^Y,\mathbb P^Z) \lesssim   \|p_{Y}\|^2_{L^2(\mathcal{M})} \begin{cases}
       m_{1,\varepsilon}^{\gamma - (d-m)}, \quad &d-m < \gamma < d-m + 2,\\
        m_{1,\varepsilon}^{2}, \quad & d-m + 2 < \gamma < d + 2.
     \end{cases}
\end{equation*}
\end{lemma}
\begin{proof}
By independence, we have that $\varphi_{Z}= \varphi_{Y} \varphi_{\varepsilon}$, furthermore
\begin{equation*}
    |1- \varphi_{\varepsilon}(u)|=|\mathbb{E}[\exp(i \frac{u^{\top}\varepsilon}{2}) (\exp(-i \frac{u^{\top}\varepsilon}{2}) - \exp(i \frac{u^{\top}\varepsilon}{2}))]|\leq 2\mathbb{E}\Big[\Big|\sin \Big(\frac{u^{\top}\varepsilon}{2}\Big) \Big|\Big]\leq |u| m_{1,\varepsilon}.
\end{equation*}
Combining this with an elementary bound on the characteristic function, we can bound
\begin{equation}\label{eq:wasserstein_like_1}
    d_{\mathsf{FS}, \gamma}(\mathbb{P}^{Y}, \mathbb{P}^{Z})\leq \int |\varphi_Y(u)|^2 \min\{4, |u|^2 m_{1,\varepsilon}^2 \} |u|^{- \gamma}\; \mathrm{d}u.
\end{equation}
We denote the co-dimension of $\mathcal{M}$ by $k \coloneqq d-m$.
By \citet[Theorem 2.1]{Hormander1973-gk}, we obtain for $h \colon (0, \infty) \rightarrow \mathbb{R}$,
\begin{equation}\label{eq:Hormander}
    h(r)\coloneqq \int_{|u|< r}|\varphi_Y(u)|^2\; \mathrm{d}u \lesssim \| p_Y\|^2_{L^2(\mathcal{M})} r^{k}.
\end{equation}
Note that the dependence on $\| p_Y\|^2_{L^2(\mathcal{M})}$ can be extracted from the proof. We split \eqref{eq:wasserstein_like_1} at $R>0$ into the inner area with $|u| < R$ and the outer area with $|u|\geq R$. Without the factor $m_{1,\varepsilon}$, we obtain for the first resulting integral using integration-by-parts for the Stieltjes-integral
\begin{equation*}
 \int_{|u| < R} |\varphi_Y(u)|^2  |u|^{2 - \gamma}\; \mathrm{d}u = \int_0^R r^{2-\gamma}\; \mathrm{d}h(r) = R^{2- \gamma}h(R) - \lim_{r \rightarrow 0}r^{2-\gamma}h(r) - (2- \gamma )\int_0^R h(r) r^{1- \gamma}\; \mathrm{d}r.
\end{equation*}
For $\gamma < k+2$, we use \eqref{eq:Hormander} to bound
\begin{equation*}
    \lim_{r \rightarrow 0}r^{2-\gamma}h(r) \lesssim   \lim_{r \rightarrow 0} \|p_Y\|^2_{L^2(\mathcal{M})} r^{k+2-\gamma}=0.
\end{equation*}
Thus, using \eqref{eq:Hormander} again
\begin{equation*}
     \int_{|u| < R} |\varphi_Y(u)|^2  |u|^{2 - \gamma}\; \mathrm{d}u \lesssim  \|p_Y\|^2_{L^2(\mathcal{M})}\Big( R^{2+k-\gamma}+ |2- \gamma| \int_0^R r^{k+1-\gamma}\; \mathrm{d}r \Big) \lesssim  \|p_Y\|^2_{L^2(\mathcal{M})}R^{2+k-\gamma}.
\end{equation*}
For the second integral, we obtain analogously in case $\gamma > k$
\begin{equation*}
     \int_{|u| \geq R} |\varphi_Y(u)|^2  |u|^{- \gamma}\; \mathrm{d}u = \int_R^{\infty} r^{-\gamma}\; \mathrm{d}h(r) \lesssim  \|p_Y\|^2_{L^2(\mathcal{M})} R^{k- \gamma}.
\end{equation*}
Choosing $R = m_{1,\varepsilon}^{-1}$ leads to
\begin{equation*}
      d_{\mathsf{FS}, \gamma}(\mathbb{P}^{Y}, \mathbb{P}^{Z}) \lesssim   \|p_Y\|^2_{L^2(\mathcal{M})} m_{1,\varepsilon}^{\gamma - k}, \qquad k < \gamma < k +2.
\end{equation*}
For $\gamma > k+2$, we obtain starting from \eqref{eq:wasserstein_like_1} and using \eqref{eq:Hormander}
\begin{align*}
     d_{\mathsf{FS}, \gamma}(\mathbb{P}^{Y}, \mathbb{P}^{Z}) &\leq  m_{1,\varepsilon}^2\Big( \int_{|u|\leq 1} |\varphi_Y(u)|^2   |u|^{2- \gamma}\; \mathrm{d}u +  \int_{|u|>1} |\varphi_Y(u)|^2   |u|^{2- \gamma}\; \mathrm{d}u \Big)\\
     & \leq m_{1,\varepsilon}^2\Big(\int_{|u|\leq 1}  |u|^{2- \gamma}\; \mathrm{d}u  + \lim_{U \rightarrow \infty } U^{2-\gamma}h(U) - 1 h(1) - (2 - \gamma)\int_1^{U} h(r) r^{1-\gamma}\; \mathrm{d}r\Big)\\
     & \lesssim  m_{1,\varepsilon}^2\Big(1 + (\gamma -2)  \|p_Y\|^2_{L^2(\mathcal{M})}  \lim_{U \rightarrow \infty }\int_1^Ur^{k+1-\gamma}\; \mathrm{d}r \Big)\\
     & \lesssim \|p_Y\|^2_{L^2(\mathcal{M})} m_{1,\varepsilon}^2 .
\end{align*}
A counterexample to show that for $\gamma = k$, $  d_{\mathsf{FS}, \gamma}(\mathbb{P}^{Y}, \mathbb{P}^{Z}) = \infty$ can be constructed by choosing a smooth compactly supported distribution $X$ on $\mathbb{R}^m $ and define $Y = (X, 0) \in \mathbb{R}^m \times\{0\}^k$. Then setting $\varepsilon = (0, G) $ with $G \sim N(0, I_k) \in \{0\}^m \times \mathbb{R}^k $.
\end{proof}

\subsection{Mean difference}\label{sec:mean_difference}
\begin{lemma} It holds that
    \begin{equation*}
      d_{\FS,\gamma}(\mu, \nu) \gtrsim \frac{|\mathbb{E}_{X \sim \mu}[X] - \mathbb{E}_{Y \sim \nu}[Y]|^2}{d+2-\gamma}, \quad \gamma \uparrow d+2.
\end{equation*}
\end{lemma}
\begin{proof}
Since for $|u| \leq 1$,
\begin{equation*}
    \mathbb{E}_{X \sim \mu}[\exp(\mathrm{i}\langle u,X\rangle)] = 1 + \mathrm{i}\langle u,\mathbb{E}_{X \sim \mu}[X]\rangle + o(|u|),
\end{equation*}
we obtain setting $\Delta m = \mathbb{E}_{X \sim \mu}[X] - \mathbb{E}_{Y \sim \nu}[Y]$
\begin{equation*}
    |\varphi_{\mu}(u) - \varphi_{\nu}(u)|^2 = |\mathrm{i}\langle u, \Delta m\rangle + o(|u|)|^2 = \langle u, \Delta m\rangle^2+ o(|u|^2).
\end{equation*}
This implies that for every $\varepsilon >0$ there exists $\delta \in (0,1)$ such that
\begin{equation*}
   \big|  |\varphi_{\mu}(u) - \varphi_{\nu}(u)|^2 -  \langle u, \Delta m\rangle^2 \big| \leq \varepsilon |u|^2, \quad 0 < |u|< \delta.
\end{equation*}
Rearranging yields for $u$ with $|u| \leq \delta $
\begin{equation*}
    |\varphi_{\mu}(u) - \varphi_{\nu}(u)|^2  \geq \langle u, \Delta m\rangle^2 - \varepsilon |u|^2.
\end{equation*}
In case $ \Delta = m$, the lower bound holds trivially. Thus, assume $\Delta m \neq 0$ and set $\varepsilon = \frac{|\Delta m|^2}{2 d}$. Then there exists $\delta \in (0,1)$ such that
\begin{align*}
    d_{\operatorname{FS}, \gamma}(\mu, \nu) 
    &\geq \int_{|u|\leq \delta } \frac{    |\varphi_{\mu}(u) - \varphi_{\nu}(u)|^2}{|u|^{\gamma}}\; \mathrm{d}u
    \geq  \int_{|u|\leq \delta } \frac{    \langle u, \Delta m\rangle^2 - \frac{|\Delta m|^2}{2 d} |u|^2}{|u|^{\gamma}}\; \mathrm{d}u 
    \\&= \int_0^1 r^{d+1-\gamma}\; \mathrm{d}r \int_{\mathbb{S}^{d-1}} \langle \theta,\Delta m\rangle^2 - \frac{|\Delta m|^2}{2 d} \; \mathrm{d}\theta\\
    & = \frac{1}{d+2-\gamma} \Big(\Delta m^{\top} \int_{\mathbb{S}^{d-1}} \theta \theta^{\top} \; \mathrm{d}\theta\Delta m +\frac{|\mathbb{S}^{d-1}||\Delta m|^2}{2 d}  \Big) = \frac{|\mathbb{S}^{d-1}|}{2d} \frac{|\Delta m|^2}{d+2-\gamma}.\qedhere
\end{align*}
\end{proof}
\subsection{Additional proofs for \Cref{sec_proofs_conditional}}
	\begin{proof}[Proof of \Cref{thm:eigenschaften_pDelta}]$ $
	\emph(i) $F_0$ is a density and since $\int \psi(x)\;\mathrm{d}x=0$, $\int_{\mathbb{R}^{d_{\mathrm{y}}}} p^{\Delta}(y|x)\; \mathrm{d}y = 1$. For the non-negativity, we only need to control the supremum norm of the perturbations and evaluate the smallest value of $F_0$ on the support of $p^{\Delta}(\cdot|x) -p^{\Delta^{\prime}}(\cdot|x)$. Due to the disjoint support of the $\psi_{i_k, r}$ and $\psi_{j_k, m}$ we have 
    \begin{equation*}
			\Big| \rho \sum_{\bar{i}}\sum_{\bar{j}} \Delta_{\bar{i} \bar{j}} \prod_{k\in[d_{\mathrm{y}}]} \psi_{i_k, r}(y_k) \prod_{k\in[d_{\mathrm{x}}]} \psi_{j_k, m}(x_k) \Big| \leq \rho r^{d_{\mathrm{y}}/2} \|\psi\|_{\infty}^{d_{\mathrm{y}} + d_{\mathrm{x}}}\le\frac{F_0^{\min}}{2},
		\end{equation*}
        where the last bound holds true by assumption and $F_0^{\min} =\inf_{y \in [0,1]^{d_{\mathrm{y}}}}F_0(y) = \Big(\frac{1-\cos(1)}{\pi^2} \Big)^{d_{\mathrm{y}}}>0$. Therefore, we conclude that $p^{\Delta}(y|x)\geq 0$ for every $y \in \mathbb{R}^{d_{\mathrm{y}}}$.
        
        \emph(ii) First, we note that $\|F_0\|_{\mathcal{H}^{\beta}}< \infty$, since 
        \begin{equation*}
            \int_{\mathbb{R}^{d_{\mathrm{y}}}}(1+|u|^2)^{\beta}|\mathcal{F}(F_0)(u)|^2\; \mathrm{du} =   \int_{\mathbb{R}^{d_{\mathrm{y}}}}(1+|u|^2)^{\beta}\Big|\prod_{k \in [d_{\mathrm{y}}]}\max\{1-|u_k|, 0\}\Big|^2\; \mathrm{d}u < \infty.
        \end{equation*}
         Then for fixed $x \in \mathbb{R}^{d_{\mathrm{x}}}$, there is only one nonzero covariate bump, whose index we label with $\bar{j}^*$. Thus, with the properties of the norm, we obtain
		\begin{align}
			\|p^{\Delta}_{Y|X}(\cdot |x)\|^2_{\mathcal{H}^\beta} & = \Big\|F_0(y)+\rho\sum_{\bar{i}} \sum_{\bar{j}} \Delta_{\bar{i}, \bar{j}}  \prod_{k \in[d_{\mathrm{x}}]} \psi_{j_k, m}(x_k)\prod_{k \in[d_{\mathrm{y}}]} \psi_{i_k, r}(y_k)\Big\|^2_{\mathcal{H}^\beta}\notag \\
			& \leq  2\big\|F_0(y)\big\|^2_{\mathcal{H}^\beta} + 2\Big\| \rho\sum_{\bar{i}} \sum_{\bar{j}} \Delta_{\bar{i}, \bar{j}}  \prod_{k \in[d_{\mathrm{x}}]} \psi_{j_k, m}(x_k)\prod_{k \in[d_{\mathrm{y}}]} \psi_{i_k, r}(y_k)\Big\|^2_{\mathcal{H}^\beta} \notag \\
			& \lesssim 1 + \rho^2 \Big|\prod_{k \in [d_{\mathrm{x}}]} \psi_{j_k^{*}, m}(x_k)\Big|^2\Big\| \sum_{\bar{i}}\Delta_{\bar{i}, \bar{j}^*}  \prod_{k \in[d_{\mathrm{y}}]} \psi_{i_k, r}(y_k)\Big\|^2_{\mathcal{H}^{\beta}} .\label{first_norm_bound}
		\end{align}
        Let $\tilde{H}(y) \coloneqq \prod_{k \in[d_{\mathrm{y}}]} \psi_{i_k, r}(y_k)$. Writing $\vec{1}=(1,\dots,1)\in\R^{d_{\mathrm{y}}}$, we have
        \begin{equation}\label{eq:inlowerboundproof}
            \mathcal{F}\tilde{H}(u) = r^{\frac{d_{\mathrm{y}}}{2}} \prod_{k \in[d_{\mathrm{y}}]} \int \psi(ry_k -i_k +1)e^{\mathrm{i}u_ky_k}\;\mathrm{d}y_k = r^{-\frac{d_{\mathrm{y}}}{2}} e^{\frac{\mathrm{i}}{r}\langle \bar{i}- \vec{1} , u \rangle} \prod_{k \in[d_{\mathrm{y}}]} \mathcal{F}\psi\Big(\frac{u_k}{r}\Big).
        \end{equation}
        Thus
        \begin{equation*}
            \sum_{\bar{i}}\Delta_{\bar{i}, \bar{j}^*}   \mathcal{F}\tilde{H}(u)  = r^{-\frac{d_{\mathrm{y}}}{2}} \prod_{k \in[d_{\mathrm{y}}]} \mathcal{F}\psi\Big(\frac{u_k}{r}\Big)  \sum_{\bar{i}} \Delta_{\bar{i}, \bar{j}^*}e^{\frac{\mathrm{i}}{r}\langle \bar{i}- \vec{1} , u \rangle} = r^{-\frac{d_{\mathrm{y}}}{2}} H \Big(\frac{u}{r} \Big) Q_{\bar{j}^*}\Big(\frac{u}{r} \Big), 
        \end{equation*}
        where $H(v) = \prod_{k \in[d_{\mathrm{y}}]} \mathcal{F}\psi(v_k)$ and $ Q_{\bar{j}^*}(v) = \sum_{\bar{i}} \Delta_{\bar{i}, \bar{j}^*}e^{\mathrm{i}\langle \bar{i}- \vec{1}, v \rangle} $. Then
        \begin{align}
            \big\| \sum_{\bar{i}}\Delta_{\bar{i}, \bar{j}^*}  \prod_{k \in[d_{\mathrm{y}}]} \psi_{i_k, r}(y_k)\big\|^2_{\mathcal{H}^{\beta}}& = r^{-d_{\mathrm{y}}}\int (1+|u|^2)^{\beta} \Big|H \Big(\frac{u}{r} \Big) \Big|^2\Big|Q_{\bar{j}^*} \Big(\frac{u}{r} \Big) \Big|^2\; \mathrm{d}u \notag \\
            & \leq r^{2\beta} \int (1+|w|^2)^{\beta} |H (w) |^2|Q_{\bar{j}^*} (w)) |^2\; \mathrm{d}w,\label{i_bound}
        \end{align}
         where the inequality follows from a change of variables and $r \geq 1$. Direct calculation, using that $\bar{i}-\vec{1}\in \mathbb{Z}^d$, yields that $Q_{\bar{j}^*}$ is $d$-dimensional $2\pi$-periodic, i.e.\ for $\ell \in \mathbb{Z}^d$ and $v \in \mathbb{R}^d$
         \begin{equation*}
             Q_{\bar{j}^*}(v + 2\pi \ell) =  Q_{\bar{j}^*}(v ).
         \end{equation*}
         For any $t \in [0, 2 \pi)$, we collect all values of the rest of the integrand, that are multiplied with the same value of $ Q_{\bar{j}^*}$ with the following function 
         \begin{equation*}
             W_{\beta}(t) \coloneqq \sum_{\ell \in \mathbb{Z}^d}(1+|t+ 2 \pi \ell|^2 )^{\beta}|H(t+ 2 \pi \ell)|^2. 
             \end{equation*}
        Now we can use that since $\psi \in C_c^{\infty}$, the Fourier transformation of $\psi$, and thus the product of these, are decaying faster than any polynomial. Thus,
        \begin{equation*}
            \sup_{t\in [2\pi)^{d_{\mathrm{y}}}} W_{\beta}(t) < \infty.
        \end{equation*}
       Since $W_{\beta}$ and $|H|^2$ are nonnegative, we can change the order of summation and integration by Tonelli's theorem. Therefore
\begin{align*}
    \big\| \sum_{\bar{i}}\Delta_{\bar{i}, \bar{j}^*}  \prod_{k \in[d_{\mathrm{y}}]} \psi_{i_k, r}(y_k)\big\|^2_{\mathcal{H}^{\beta}}& \leq \int_{[2\pi)^{d_{\mathrm{y}}}}  W_{\beta}(t)|Q_{\bar{j}^*} (t)) |^2\; \mathrm{d}t\leq   \sup_{t\in [2\pi)^{d_{\mathrm{y}}}} W_{\beta}(t) \int_{[2\pi)^{d_{\mathrm{y}}}}  |Q_{\bar{j}^*} (t)) |^2\; \mathrm{d}t.
\end{align*}
Now we can use
\begin{equation}\label{eq:Q_squared_bound}
\begin{aligned}
    \int_{[2\pi)^{d_{\mathrm{y}}}}  |Q_{\bar{j}^*} (t) |^2\; \mathrm{d}t & = \int_{[2\pi)^{d_{\mathrm{y}}}} \sum_{\bar{i}} \sum_{\bar{i}^{\prime}} \Delta_{\bar{i}, \bar{j}^*}\Delta_{\bar{i}^{\prime}, \bar{j}^*} e^{\mathrm{i} \langle \bar{i}- \bar{i}^{\prime}, t\rangle}\; \mathrm{d}t\\ & = \sum_{\bar{i}} \sum_{\bar{i}^{\prime}} \Delta_{\bar{i}, \bar{j}^*}\Delta_{\bar{i}^{\prime}, \bar{j}^*}  \prod_{k = 1}^{d_{\mathrm{y}}}\int_0^{2\pi}e^{\mathrm{i}(\bar{i}_k - \bar{i}_k^{\prime})t_k}\; \mathrm{d}t_k \\
    &= \sum_{\bar{i}} \sum_{\bar{i}^{\prime}}  \Delta_{\bar{i}, \bar{j}^*}\Delta_{\bar{i}^{\prime}, \bar{j}^*} (2\pi)^{d_{\mathrm{y}}} \mathds{1}_{\bar{i} = \bar{i}^{\prime}}\\
    & =(2\pi)^{d_{\mathrm{y}}} \sum_{\bar{i}} \Delta_{\bar{i}, \bar{j}^*}^2\\
    & = (2\pi)^{d_{\mathrm{y}}} r^{d_{\mathrm{y}}}.
\end{aligned}
\end{equation}
Combining this with \eqref{first_norm_bound} and \eqref{i_bound}, we obtain
\begin{equation*}
    \|p^{\Delta}_{Y|X}(\cdot |x)\|^2_{\mathcal{H}^\beta} \lesssim 1 + \rho^2 r^{2\beta + d_{\mathrm{y}}}.
\end{equation*}
Taking the square root yields the claim.

		\emph(iii) 
		We note that the partial derivatives of the mapping $x \mapsto \varphi_x^\Delta$ exist by construction and regularity of $\psi$. Write $\alpha=\tau+\eta$ for $\tau=\lfloor\alpha\rfloor$. In view of \eqref{eq:inlowerboundproof} and again due to the disjoint support, we have 
        for $x, x^{\prime} \in \mathbb{R}^{d_{\mathrm{x}}}$ and $|\nu| = \tau$
		\begin{equation*}
			\|\partial_x^{\nu} \varphi^{\Delta}_x -\partial_x^{\nu}\varphi^{\Delta}_{x^{\prime}}\|^2_{\gamma} \lesssim  \rho^2\sum_{ \bar{j}} \big|\partial_x^{\nu}\prod_{k \in [d_{\mathrm{x}}]}\psi_{j_k, m}(x_k) - \partial_x^{\nu}\prod_{k \in [d_{\mathrm{x}}]}\psi_{j_k, m}(x^{\prime}_k)\big|^2 r^{-d_{\mathrm{y}}} \int \frac{1}{|u|^{\gamma}}\Big|H \Big(\frac{u}{r} \Big) Q_{\bar{j}}\Big(\frac{u}{r} \Big)\Big|^2 \; \mathrm{d}u,
		\end{equation*}
        where $H$ and $Q_{\bar{j}}$ are defined as in the proof of part (ii).
For the remaining integral, we note that
\begin{equation*}
    r^{-d_{\mathrm{y}}} \int \frac{1}{|u|^{\gamma}}\Big|H \Big(\frac{u}{r} \Big) Q_{\bar{j}}\Big(\frac{u}{r} \Big)\Big|^2 \; \mathrm{d}u = r^{- \gamma}  \int \frac{1}{|v|^{\gamma}}\Big|H (v)) Q_{\bar{j}}(v))\Big|^2 \; \mathrm{d}v. 
\end{equation*}
We set \begin{equation*}
    W_\gamma(t):=\sum_{\ell \in \mathbb{Z}^d}|t+2 \pi \ell|^{-\gamma}|H(t+2 \pi \ell)|^2, \quad t \in[-\pi, \pi)^d,
\end{equation*}
where we set the summand to zero in case $t + 2 \pi \ell = 0$. Since by assumption
$\int \psi(u)\; \mathrm{d}u = 0$ and $\int u \psi(u)\; \mathrm{d}u=0$, we have for $|u|\leq 1$,
\begin{equation*}
    |\mathcal{F}\psi (u)|\lesssim |u|^2.
\end{equation*}
Thus, for $0 < |v| \leq 1$ since $\gamma < 4d_{\mathrm{y}}$
\begin{equation*}
    |v|^{-\gamma}|H(v)|^2 \lesssim|v|^{-\gamma} \prod_{\ell=1}^{d_{\mathrm{y}}}\left|v_{\ell}\right|^{4} \leq|v|^{4 d_{\mathrm{y}}-\gamma} \lesssim 1.
\end{equation*}
Since $\psi \in C_c^{\infty}$, the function $H$ decays faster than any polynomial, hence
\begin{equation*}
    \|W_\gamma\|_{L^{\infty}\left([-\pi, \pi)^d\right)} \lesssim 1.
\end{equation*}
Now we can use the periodicity as argued in the proof of part (ii) and the bound obtained in \eqref{eq:Q_squared_bound} to conclude
\begin{equation*}
     \int \frac{1}{|v|^{\gamma}}\Big|H (v)) Q_{\bar{j}}(v))\Big|^2 \; \mathrm{d}v \lesssim r^{d_{\mathrm{y}}}
\end{equation*}

		Due to the disjoint support of the $\varphi_{\bar{i},r}$, there are at most two indices $\bar{j}$ such that the summands are nonzero. Let $j^*$ be one of those indices. Then
		\begin{align*}
			\Big|\partial_x^{\nu}\prod_{k \in [d_{\mathrm{x}}]}\psi_{j^*_k, m}(x_k)& - \partial_x^{\nu}\prod_{k \in [d_{\mathrm{x}}]}\psi_{j^*_k, m}(x^{\prime}_k)\Big| \\&  =\Big| \sum_{k \in[d_{\mathrm{x}}]} \Big(\prod_{i =1}^{k-1} \psi^{(\nu_i)}_{j^*_i, m}(x_i) \Big) (\psi^{(\nu_k)}_{j^*_k, m}(x_k) - \psi^{(\nu_k)}_{j^*_k, m}(x^{\prime}_k)) \Big(\prod_{i =k+1}^{d_{\mathrm{x}}} \psi^{(\nu_i)}_{j^*_i, m}(x^{\prime }_i) \Big)\Big|\\
			& \leq m^{\tau}\max_{\ell \in \{1,...,\tau\}}\|\psi^{(\ell)}\|^{d_{\mathrm{x}} -1}_{\infty} \sum_{k \in[d_{\mathrm{x}}]}  |\psi^{(\nu_k)}_{j^*_k, m}(x_k) - \psi^{\nu_k}_{j^*_k, m}(x^{\prime}_k)| \\
			& \leq m^{\tau}\max_{\ell \in \{1,...,\tau\}}\|\psi^{(\ell)}\|^{d_{\mathrm{x}} -1}_{\infty}  \sum_{k \in[d_{\mathrm{x}}]}  (2\|\psi^{(\nu_k)}\|_{\infty} \wedge\|\psi^{(\nu_k+1)}\|_{\infty} m|x_k-x_k^{\prime}|)\\
			& \lesssim  m^{\tau}   \sum_{k \in[d_{\mathrm{x}}]} (1 \wedge m|x_k-x_k^{\prime}|)\\
			& \lesssim m^{\eta+\tau} |x-x^{\prime}|^{\eta}.
		\end{align*}  The bound for the other index follows analogously.
		Thus we can further bound
		\begin{align*}
			\| \partial_x^{\nu} \varphi^{\Delta}_x -\partial_x^{\nu} \varphi^{\Delta}_{x^{\prime}}\|^2_{\gamma} & \lesssim\rho^2r^{d_{\mathrm{y}}-\gamma} m^{2 \alpha}|x-x^{\prime}|^{2\eta}.\qedhere
		\end{align*}
\end{proof}
	\begin{proof}[Proof of \Cref{thm:KL_Bound}]
    Note that
    \[
      \operatorname{KL}\big(\mathbb P_{X,Y}^{\Delta}\ |\ \mathbb P_{X,Y}^{\Delta'}\big)=\E_X\big[\operatorname{KL}\big(\mathbb P_{Y|X}^{\Delta}\ |\ \mathbb P_{Y|X}^{\Delta'}\big)\big].
    \]
    Since the Kullback-Leibler divergence can be bounded by the $\chi^2$-divergence, see \citet[Lemma 2.7]{tsybakov2009}, we obtain together with \Cref{thm:eigenschaften_pDelta}(i) 
	\begin{align*}
		\operatorname{KL}(p^{\Delta}_{Y|X}(\cdot|x)|p^{\Delta^{\prime}}_{Y|X}(\cdot|x) ) &\leq \int_{[0,1]^{d_{\mathrm{y}}}} \frac{(p^{\Delta}_{Y|X}(y|x)-p^{\Delta^{\prime}}_{Y|X}(y|x))^2}{p^{\Delta^{\prime}}_{Y|X}(y|x)}\; \mathrm{d}y\\
		& \leq  \frac{2}{F_0^{\min}}\int_{[0,1]^{d_{\mathrm{y}}}} (p^{\Delta}_{Y|X}(y|x)-p^{\Delta^{\prime}}_{Y|X}(y|x))^2\; \mathrm{d}y\\
		& \leq   \frac{2}{F_0^{\min}}\rho^2 \sum_{\bar{i}}\sum_{\bar{j}} (\Delta_{\bar{i}, \bar{j}} - \Delta^{\prime}_{\bar{i}, \bar{j}}) \prod_{k \in [d_{\mathrm{x}}]}\psi^2_{j_k, m}(x_k) \int \prod_{k \in d_{\mathrm{y}}}\psi^2_{i_k, r}(y_k)\; \mathrm{d}y, 
	\end{align*}
	where the last inequality follows from the disjoint support of the disturbance functions.
	Furthermore
	\begin{align*}
		\int \prod_{k \in [d_{\mathrm{y}}]}\psi^2_{i_k, r}(y_k)\d y & = \prod_{k \in [d_{\mathrm{y}}]} \int \psi^2_{i_k, r}(y_k)\d y_k
		 = r^{d_{\mathrm{y}}}\prod_{k \in [d_{\mathrm{y}}]} \int \psi^2(ry_k -i_k +1)\d y_k
		 = 1.
	\end{align*}
	Thus
	\begin{equation*}
		\operatorname{KL}(p^{\Delta}_{Y|X}(\cdot|x)|p^{\Delta^{\prime}}_{Y|X}(\cdot|x) ) \lesssim \rho^2 r^{d_{\mathrm{y}}} \sum_{\bar{j}}  \prod_{k \in [d_{\mathrm{x}}]}\psi^2_{j_k, m}(x_k).
	\end{equation*}
	Integration yields
	\begin{align*}
		\operatorname{KL}\big(\mathbb P_{X,Y}^{\Delta}\ |\ \mathbb P_{X,Y}^{\Delta'}\big) & \lesssim \rho^2 r^{d_{\mathrm{y}}} \int \sum_{\bar{j}}  \prod_{k \in [d_{\mathrm{x}}]}\psi^2_{j_k, m}(x_k) p_X(x)\; \mathrm{d}x
		\lesssim \rho^2 r^{d_{\mathrm{y}}}, 
	\end{align*}
	where the last inequality follows from the disjoint support of the functions $\psi_{j_k, m}$ and the assumption that $\|\psi\|_{\infty}< \infty$.
\end{proof}
 \begin{proof}[Proof of \Cref{thm:lower_bound_fourier}]
	By the Varshamov-Gilbert construction \cite[Lemma 2.9]{tsybakov2009} there exists a set $T$ of densities $p_{Y|X}^{\Delta}$ with $\Delta \in \{ \pm 1\}^{r^{d_{\mathrm{y}}}m^{d_{\mathrm{x}}}}$ such that $|T| \geq  2^{r^{d_{\mathrm{y}}} m^{d_{\mathrm{x}}}/8}$ and $d_H(\Delta, \Delta^{\prime}) \geq \frac{r^{d_{\mathrm{y}}}m^{d_z}}{8}$ for $p_{Y|X}^{\Delta}, p_{Y|X}^{\Delta^{\prime}}\in T$.
	
	For the difference between the two densities $p^{\Delta}_{Y|X}, p^{\Delta^{\prime}}_{Y|X}\in T$ we obtain
	\begin{equation*}
		p^{\Delta}_{Y|X}(y|x)-p^{\Delta^{\prime}}_{Y|X}(x|y) = \rho \sum_{\bar{i}} \sum_{\bar{j}} (\Delta_{\bar{i}, \bar{j}} - \Delta^{\prime}_{\bar{i}, \bar{j}})\prod_{k \in[d_{\mathrm{y}}]} \psi_{i_k, r}(y_k) \prod_{k \in[d_{\mathrm{x}}]} \psi_{j_k, m}(x_k),
	\end{equation*}
	where $\Delta_{\bar{i}, \bar{j}} - \Delta^{\prime}_{\bar{i}, \bar{j}} \in \{\pm 2, 0\}$. We abbreviate $b_{\bar{j}}(x) \coloneqq \prod_{k \in[d_{\mathrm{x}}]} \psi_{j_k, m}(x_k)$ and $a_{\bar{i}}(y) \coloneqq \prod_{k \in[d_{\mathrm{y}}]} \psi_{i_k, r}(y_k) $. 
	Then \begin{align*}
		&	|\varphi_x^{\Delta}(u)- \varphi_x(u)^{\Delta^{\prime}}|^2 \\&= \rho^2\Big(\sum_{\bar{i}} \sum_{\bar{j}} (\Delta_{\bar{i}, \bar{j}} - \Delta^{\prime}_{\bar{i}, \bar{j}})\mathcal{F}(a_{\bar{i}})(u) b_{\bar{j}}(x)\Big) \cdot  \Big(\sum_{\bar{i}} \sum_{\bar{j}} (\Delta_{\bar{i}, \bar{j}} - \Delta^{\prime}_{\bar{i}, \bar{j}})\overline{\mathcal{F}(a_{\bar{i}})(u)} b_{\bar{j}}(x)\Big).
	\end{align*}   
    Thus we obtain 
	\begin{align*}
		\E_X\big[d_{\FS,\gamma}(p^\Delta_{Y|X},p^{\Delta'}_{Y|X})\big]
        &=\int \int \frac{|\varphi^{\Delta}_x (u) - \varphi^{\Delta^{\prime}}_x (u)|^2}{|u|^{\gamma}}\; \mathrm{d}u \; p_{X}(x)\d x  \\&= \rho^2 \sum_{ \bar{j}}  \int (b_{\bar{j}}(x))^2\int \frac{|\sum_{\bar{i}}(\Delta_{\bar{i}, \bar{j}}-\Delta^{\prime}_{\bar{i}, \bar{j}} )\mathcal{F}(a_{\bar{i}})(u)|^2}{|u|^{\gamma}}\; \mathrm{d}u \; p_X(x)\; \mathrm{d}x.
	\end{align*}
	For the integral in $x$, 
	\begin{align}
		\int  (b_{\bar{j}}(x))^2p_X(x)\; \mathrm{d}x & =\int \prod_{k \in [d_{\mathrm{x}}]}\psi^2(mx_k-i_k+1)p_X(x)\; \mathrm{d}x\notag\\
		& \geq \frac{1}{c}\int\prod_{k \in [d_{\mathrm{x}}]}  \psi^2(mx_k-i_k+1)\; \mathrm{d}x \notag\\
		& = m^{-d_{\mathrm{x}}} c^{-1}\int \prod_{k \in [d_{\mathrm{x}}]} \psi^2(w_k)\; \mathrm{d}w \notag\\
		& = m^{-d_{\mathrm{x}}}c^{-1}. \label{eq:lower_bound_x}
	\end{align}
For the integral in $u$, we use the same periodicity argument as is the proof of \Cref{thm:eigenschaften_pDelta}(ii) and rewrite 
\begin{equation*}
    \sum_{\bar{i}}(\Delta_{\bar{i}, \bar{j}}-\Delta^{\prime}_{\bar{i}, \bar{j}} )\mathcal{F}(a_{\bar{i}})(u)=r^{-\frac{d_{\mathrm{y}}}{2}} H \Big(\frac{u}{r} \Big) Q_{\bar{j}^*}\Big(\frac{u}{r} \Big), 
        \end{equation*}
        where $H(v) = \prod_{k \in[d_{\mathrm{y}}]} \mathcal{F}\psi(v_k)$ and $ Q_{\bar{j}}(v) = \sum_{\bar{i}} (\Delta_{\bar{i}, \bar{j}} - \Delta^{\prime}_{\bar{i}, \bar{j}}) e^{\mathrm{i}\langle \bar{i}- \vec{1}, v \rangle} $. Similar to the approach in \Cref{thm:eigenschaften_pDelta}(ii), a change of variables leads to 
        \begin{equation}\label{eq:reduction_to_2pi}
            \int \frac{|\sum_{\bar{i}}(\Delta_{\bar{i}, \bar{j}}-\Delta^{\prime}_{\bar{i}, \bar{j}} )\mathcal{F}(a_{\bar{i}})(u)|^2}{|u|^{\gamma}}\; \mathrm{d}u =  r^{-\gamma}\int_{\mathbb{R}^d}|Q_{\bar{j}}(v)|^2|v|^{-\gamma}|H(v)|^2 d v
             = r^{-\gamma}\int_{[0,2\pi)^{d_{\mathrm{y}}}} W_{\gamma}(t)|Q_{\bar{j}}(t)|^2\; \mathrm{d}t,
        \end{equation}
with
\begin{equation*}
    W_{\gamma}(t) \coloneqq \sum_{\ell \in \mathbb{Z}^d} |t+ 2\pi \ell|^{- \gamma}|H(t+ 2\pi \ell)|^2, 
\end{equation*}
where we again used the non-negativity of $|Q_{\bar{j}}(\cdot)|^2|\cdot|^{-\gamma}$ and $|Q_{\bar{j}}(\cdot)|^2$ to change the order of integration and summations. We note that in case $t+2\pi \ell = 0 $, then $H(0) = \prod_{k \in [d_{\mathrm{y}}]}\mathcal{F}\psi(0) = \prod_{k \in [d_{\mathrm{y}}]}\int_0^1 \psi(x)\; \mathrm{d}x = 0$, thus we can set the corresponding terms to $0$ avoiding division by $0$. 
Additionally, we the note that the right expression in \eqref{eq:reduction_to_2pi} is well defined since by assumption on $\psi$
\begin{equation*}
    \int_{[0,2\pi)^{d_{\mathrm{y}}}}W_{\gamma}(t) \; \mathrm{d}t = \int_{\mathbb{R}^d} |v|^{-\gamma} |H(v)|^2 \; \mathrm{d}v \leq \Big( \int_{\mathbb{R}}|v_1|^{- \gamma}|\mathcal{F}\psi(v_1)|^2 \; \mathrm{d}v_1 \Big) \prod_{k = 2}^{d_{\mathrm{y}}}\int_{\mathbb{R}} |\mathcal{F}\psi (v_k)|^2 \; \mathrm{d}v_k < \infty,
\end{equation*}
and $Q_{\bar{j}}$ is bounded on $[0, 2\pi)^{d_{\mathrm{y}}}$.
Our goal is to bound $W_{\gamma}(t)$ from below. First, note that for $t \in [0, 2\pi)^{d_{\mathrm{y}}}$
\begin{equation*}
    \sum_{\ell \in \mathbb{Z}}|H(t+ 2\pi \ell)|^2 = \prod_{k \in d_{\mathrm{y}}} \sum_{\ell_k \in \mathbb{Z}} |\mathcal{F}\psi(t_{k} +2 \pi \ell_k)|^2.
\end{equation*}
Recall that for the space $L^2([0,1], \mathbb{C})$, $\{e_{\ell} \colon \ell \in \mathbb{Z}\}$ with $e_\ell (x) \coloneqq e^{2 \pi \mathrm{i}  \ell x}$ is an orthonormal basis, the complex Fourier basis. Define the function $g_s(x) \coloneqq \psi(x)e^{\mathrm{i}sx}$ for $s \in [0, 2 \pi)$, then using Parseval's identity
\begin{equation*}
      1= \int_0^1|\psi(x)|^2\; \mathrm{d}x = \int_0^1|g_s(x)|^2\; \mathrm{d}x = \sum_{\ell \in \mathbb{Z}} |\langle g_s, e_{\ell}\rangle|^2= \sum_{\ell \in \mathbb{Z}} | \mathcal{F}\psi(s-2\pi \ell)|^2= \sum_{\ell \in \mathbb{Z}} | \mathcal{F}\psi(s+2\pi \ell)|^2.
\end{equation*}
Therefore,
\begin{equation*}
    \sum_{\ell \in \mathbb{Z}}|H(\ell+ 2\pi k)|^2 = 1.
\end{equation*}
Additionally, since $\psi \in C^{\infty}$, the Fourier coefficients decay faster than any polynomial. Hence, there is a constant $L_{\psi, d} >0$, depending just on $d$ and $\psi$, such that
\begin{equation*}
    \sup _{t \in[0,2 \pi)^d} \sum_{|\ell|>L_{\psi, d}}|H(t+2 \pi \ell)|^2 \leq \frac{1}{2}.
\end{equation*}
Next, for $t \in [0, 2\pi)^{d_{\mathrm{y}}}$ and $\ell \in \mathbb{Z}^{d_{\mathrm{y}}}$ with $|\ell|\leq L_{\psi, d}$, we have
\begin{equation*}
    |t+ 2\pi \ell|\leq |t| + |2\pi \ell| \leq 2 \pi \sqrt{d} + 2 \pi L_{\psi,d}.
\end{equation*}
Thus, in case $t+ 2\pi \ell \neq 0$, 
\begin{equation*}
    |t+ 2\pi \ell|^{- \gamma} \geq (2 \pi(\sqrt{d} + L_{\psi,d}) )^{-\gamma}.
\end{equation*}
Hence,
\begin{equation*}
     W_{\gamma}(t) \geq \sum_{\substack{\ell \in \mathbb{Z}^d\\ |\ell| \leq L_{\psi,d}}} |t+ 2\pi \ell|^{- \gamma}|H(\ell+ 2\pi k)|^2
     \geq \frac{(2 \pi(\sqrt{d + L_{\psi,d}}) )^{-\gamma}}{2}.
\end{equation*}
For \eqref{eq:reduction_to_2pi} we obtain
\begin{equation*}
    \int \frac{|\sum_{\bar{i}}(\Delta_{\bar{i}, \bar{j}}-\Delta^{\prime}_{\bar{i}, \bar{j}} )\mathcal{F}(a_{\bar{i}})(u)|^2}{|u|^{\gamma}}\; \mathrm{d}u \gtrsim r^{- \gamma} \int_{[0, 2\pi)^{d_{\mathrm{y}}}} |Q_{\bar{j}}(t)|^2\; \mathrm{d}t. 
\end{equation*}
Now we can proceed similar to \eqref{eq:Q_squared_bound} and obtain
\begin{equation*}
    \int_{[0, 2\pi)^{d_{\mathrm{y}}}} |Q_{\bar{j}}(t)|^2\; \mathrm{d}t = (2\pi)^{d_{\mathrm{y}}} \sum_{\bar{i}} (\Delta_{\bar{i}, \bar{j}} - \Delta^{\prime}_{\bar{i}, \bar{j}})^2.
\end{equation*}
Combined with \eqref{eq:lower_bound_x}, we obtain
\begin{equation*}
    \E_X\big[d_{\FS,\gamma}(p^\Delta_{Y|X},p^{\Delta'}_{Y|X})\big]\gtrsim \rho^2 m^{-d_{\mathrm{x}}}r^{- \gamma} \sum_{\bar{j}}\sum_{\bar{i}}(\Delta_{\bar{i}, \bar{j}} - \Delta^{\prime}_{\bar{i}, \bar{j}})^2=4d_H(\Delta,\Delta')\rho^{2} r^{-\gamma}m^{-d_{\mathrm{x}}}
        \gtrsim r^{d_{\mathrm{y}}-\gamma}\rho^{2}. \qedhere
\end{equation*}
\end{proof}

\begin{proof}[Proof of \Cref{thm:bounded_fallback}]
    By construction, we have in this case for every $x$
    \begin{equation}\label{eq:fourier_gauss}
        \hat{\varphi}_x(u) = \exp\Big( -\frac{|u|^2}{2}\Big).
    \end{equation}
    We split the integral in two parts
    \begin{equation*}
        \int \frac{|	\hat{\varphi}_{x}(u) - \varphi_{x}(u) |^2}{|u|^{\gamma}}\; \mathrm{d}u =  \int_{|u|\leq 1} \frac{|	\hat{\varphi}_{\bar{X}_1}(u) - \varphi_{\bar{X}_1}(u) |^2}{|u|^{\gamma}}\; \mathrm{d}u+ \int_{|u|>1} \frac{|	\hat{\varphi}_{x}(u) - \varphi_{x}(u) |^2}{|u|^{\gamma}}\; \mathrm{d}u.
    \end{equation*}
    For the first term, we bound 
    \begin{equation*}
        |	\hat{\varphi}_{x}(u) - \varphi_{x}(u) | \leq    |	\hat{\varphi}_{x}(u) - 1 | +   |	1 - \varphi_{x}(u) |. 
    \end{equation*}
    We can rewrite
    \begin{align*}
          |	1 - \varphi_{x}(u) | = \big|\mathbb{E}\big[e^{i u^{\top} Y}-1 \mid X=x\big]\big| &\leq \mathbb{E}\big[\big|e^{i u^{\top} Y}-1 \big|\mid X=x\big]\\
          &\leq \mathbb{E}\big[\big| u^{\top}Y  \big|\mid X=x\big] \leq |u| \mathbb{E}\big[|Y |\mid X=x\big] \lesssim |u|,
    \end{align*}
    where we used $|e^{it}-1|\leq|t|$ in the second inequality and the assumption that the conditional moments up to order $2$ are finite in the last inequality. For the estimator, an analogue bound yields
    \begin{equation*}
         |	\hat{\varphi}_{x}(u) - 1 | \leq  |u| \mathbb{E}_{Y \sim \mathcal{N}(0, I_{d_{\mathrm{y}}})}[|Y|]\lesssim |u|.
    \end{equation*}
    Thus 
    \begin{equation*}
         \int_{|u|\leq 1} \frac{|	\hat{\varphi}_{\bar{X}_1}(u) - \varphi_{\bar{X}_1}(u) |^2}{|u|^{\gamma}}\; \mathrm{d}u \lesssim  \int_{|u|\leq 1} |u|^{2-\gamma}\; \mathrm{d}u,
    \end{equation*}
    which is finite if and only if $d_{\mathrm{y}} +2 > \gamma$. For the second integral, we can bound
    \begin{equation*}
         \int_{|u|>1} \frac{|	\hat{\varphi}_{x}(u) - \varphi_{x}(u) |^2}{|u|^{\gamma}}\; \mathrm{d}u \leq 2 \int |\hat{\varphi}_{x}(u) |^2 \; \mathrm{d}u + 2  \int |\varphi_{x}(u) |^2 \; \mathrm{d}u.
    \end{equation*}
    The first integral is finite in view of \eqref{eq:fourier_gauss}. By assumption on the unknown distribution
    \begin{equation*}
        \int |\varphi_{x}(u) |^2 \; \mathrm{d}u \leq   \int (1+|u|^2)^\beta|\varphi_{x}(u) |^2 \; \mathrm{d}u\leq \Gamma < \infty. \qedhere
    \end{equation*}
\end{proof}
\begin{proof}[Proof of \Cref{thm:high_prob_event_E}]
   Inspired by \cite{schmidt2024generative}, we are going to use the Chernoff-type bound for matrices from \citet[Theorem 1.1]{Tropp2012matrices}. We first define for $i \in \{1,...,n\}$
\begin{equation*}
    M_i \coloneqq K^{\mathrm{x}}\Big(\frac{X_i-x}{h_{\mathrm{x}}}\Big) V\Big(\frac{X_i-x}{h_{\mathrm{x}}}\Big)V^{\top}\Big(\frac{X_i-x}{h_{\mathrm{x}}}\Big),
\end{equation*}
which is symmetric since $V\big(\frac{X_i-x}{h_{\mathrm{x}}}\big)V^{\top}\big(\frac{X_i-x}{h_{\mathrm{x}}}\big)$ is symmetric. Further, $M_1,...,M_n$ are independent and identically distributed and there is a constant $R_M>0$ that depends on $\ell$ such that
\begin{equation*}
     \lambda_{\max}(M_i) \leq \|K^{\mathrm{x}}\|_{\infty}\max_{u \in \operatorname{supp}(K^{\mathrm{x}})} \lambda_{\max}\big(V(u)V^{\top}(u))\big) \leq  \|K^{\mathrm{x}}\|_{\infty} \max_{u \in \operatorname{supp}(K^{\mathrm{x}})}|V(u)|^2 \leq R_M.
\end{equation*}
Using that the smallest eigenvalue is the infimum over the Rayleigh quotient, we obtain
\begin{align*}
   \lambda_{\min}\Big(\mathbb{E}\Big[\sum_{i = 1}^n M_i\Big]\Big) &= \lambda_{\min}\Big(n \int K^{\mathrm{x}}\Big(\frac{z-x}{h_{\mathrm{x}}}\Big) V\Big(\frac{z-x}{h_{\mathrm{x}}}\Big)V^{\top}\Big(\frac{z-x}{h_{\mathrm{x}}}\Big)p_X(z)\; \mathrm{d}z\Big)\\
    & = nh_{\mathrm{x}}^{d_{\mathrm{x}}}\lambda_{\min}\Big( \int K^{\mathrm{x}}(w) V(w)V^{\top}(w)p_X(h_{\mathrm{x}}w+x)\; \mathrm{d}w\Big)\\
& =  nh_{\mathrm{x}}^{d_{\mathrm{x}}}\inf _{|a|=1} \int K^{\mathrm{x}}(w)(a^{\top} V(w))^2 p_X(h_{\mathrm{x}}w+x) \; \mathrm{d}w\\
&\geq n h_{\mathrm{x}}^{d_{\mathrm{x}}}p_{\min} \inf _{|a|=1} \int_{\{w \in \mathbb{R}^{d_{\mathrm{x}}}\colon x+h_{\mathrm{x}}w \in (0,1)^{d_{\mathrm{x}}}\}} K^{\mathrm{x}}(w)\left(a^{\top} V(w)\right)^2  \; \mathrm{d}w.
\end{align*}
Next, we are going to show that the set $\Omega_{x,i} \coloneqq \{w_i \in \mathbb{R}\colon x_i+h_{\mathrm{x}} w_i \in (0,1)\}$ for $i \in \{1,...,d_{\mathrm{x}} \}$ contains either the interval $(-R, 0)$ or  the interval $(0,R)$ or both of them. Note that $(-R, 0)\subset  \Omega_{x,i}$ is equivalent to $x_i\ge Rh_{\mathrm{x}}$, while $(0, R)\subset  \Omega_{x,i}$ is equivalent to $x_i \leq 1-Rh_{\mathrm{x}}$. As soon as $Rh_{\mathrm{x}}<1/2$ one of the two conditions has to be satisfied and thus at least one of the intervals $(-R, 0)$ or $(0,R)$ is a subset of  $\Omega_{x,i}$. Let $\mathcal{Q}$ be the class of all sets 
\begin{equation*}
    Q  = \prod_{i = 1}^{d_{\mathrm{x}}} I_i, \quad \text{with} \quad I_j \in \{(-R, 0), (0,R) \}.
\end{equation*}
Then $\mathcal{Q}$ contains $2^{d_{\mathrm{x}}}$ different sets and is thus finite. Taking the minimum over all sets $Q \in \mathcal{Q}$ leads to the lower bound
 \begin{align*}
      \lambda_{\min}(\mathbb{E}\Big[\sum_{i = 1}^n M_i\Big]\Big) & \geq  n h_{\mathrm{x}}^{d_{\mathrm{x}}}p_{\min} \min_{Q \in \mathcal{Q}}\inf _{|a|=1} \int_{Q} K^{\mathrm{x}}(w)(a^{\top} V(w))^2  \; \mathrm{d}w\\
      & \geq  n h_{\mathrm{x}}^{d_{\mathrm{x}}}p_{\min} \kappa \min_{Q \in \mathcal{Q}}\inf _{|a|=1} \int_{Q} (a^{\top} V(w))^2  \; \mathrm{d}w.
 \end{align*}
Since for any $a$ with $|a|=1$, $a^{\top} V(w)$ is a polynomial that is not constant $0$ and its root is a null set, there exists a $c_Q>0$ independent of $n$ and both bandwidths such that
\begin{equation*}
    \min_{Q \in \mathcal{Q}} \inf _{|a|=1} \int_Q (a^{\top} V(w))^2 \; \mathrm{d}w \geq c_Q >0.
\end{equation*}
Thus \begin{equation*}
       \lambda_{\min}\Big(\mathbb{E}\Big[\sum_{i = 1}^n M_i\Big]\Big) \geq nh_{\mathrm{x}}^{d_{\mathrm{x}}}p_{\min}\kappa c_Q.
\end{equation*}
Hence, we can apply \citet[Theorem 1.1]{Tropp2012matrices} with $\delta = \frac{1}{2}$ and obtain, with $m$ denoting the dimension of the image of $V$, 
\begin{align*}
\mathbb{P}\Big(\lambda_{\min}\Big(\sum_{i = 1}^n M_i\Big) \leq \frac{1}{2}p_{\min}\kappa c_Qnh_{\mathrm{x}}^{d_{\mathrm{x}}}\Big) &\leq \mathbb{P}\Big(\lambda_{\min}\Big(\sum_{i = 1}^n M_i\Big) \leq \frac{1}{2}  \lambda_{\min}\Big(\mathbb{E}\Big[\sum_{i = 1}^n M_i\Big]\Big)\Big) \\&\leq m \exp\Big(- \frac{1-\log(2)}{2} \frac{\lambda_{\min}(\mathbb{E}[\sum_{i = 1}^n M_i])}{R_M} \Big)\\
& \leq  m \exp\Big(- \frac{1-\log(2)}{2 R_M} p_{\min}\kappa c_Q nh_{\mathrm{x}}^{d_{\mathrm{x}}}\Big).
\end{align*}
Since the number of $d_{\mathrm{x}}$-tuples of non-negative integers whose sum equals $z$ is $\binom{z+d_{\mathrm{x}}-1}{d_{\mathrm{x}}-1}= \binom{d_{\mathrm{x}} +z -1}{z}$, 
\begin{equation*}
    m = \sum_{z = 0}^{\ell}\binom{d_{\mathrm{x}} +z -1}{z} = \binom{d_{\mathrm{x}} + \ell}{\ell},
\end{equation*}
where the second equality is due to the hockey-stick identity. This leads to the first high probability bound.
Since $K^{\mathrm{x}}$ has compact support, there is a constant $r_{K^{\mathrm{x}}}$ such that
   \begin{equation*}
       \left\{K^{\mathrm{x}}\left(\frac{X_i-x}{h_{\mathrm{x}}}\right)>0\right\} \subseteq\left\{\left|X_i-x\right| \leq r_{K^{\mathrm{x}}} h_{\mathrm{x}}\right\}.
   \end{equation*}
   Hence, since $p_X$ is bounded and the Lebesgue measure is translation invariant
   \begin{equation*}
       \mathbb{E}\left[N_x\right] \leq n \mathbb{P}\left(|X-x| \leq  r_{K^{\mathrm{x}}} h_{\mathrm{x}}\right) \leq n \int_{\left\{z:|z-x| \leq r_{K^{\mathrm{x}}} h_{\mathrm{x}}\right\}} p_X(z) \; \mathrm{d}z \leq n p_{\max}\operatorname{Vol}\left(B\left(0, r_{K^{\mathrm{x}}} h_{\mathrm{x}}\right)\right) \lesssim  n  h^{d_{\mathrm{x}}}_x.
   \end{equation*}
   Define $Z_i \coloneqq \mathds{1}\{K^{\mathrm{x}}\big(\frac{X_i-x}{h_{\mathrm{x}}}\big) >0 \}$ and $\xi_i \coloneqq Z_i - \mathbb{E}[Z_i]$. Then $|Z_i|\leq 1$ almost surely and
   \begin{equation*}
       \sum_{i = 1}^n \mathbb{E}[\xi_i^2]=  \sum_{i = 1}^n \mathbb{E}[Z_i^2] -\mathbb{E}[Z_i]^2 \leq  \sum_{i = 1}^n \mathbb{E}[Z_i^2] =  \sum_{i = 1}^n \mathbb{E}[Z_i]= \mathbb{E}[N_x] \le Cnh_{\mathrm{x}}^{d_{\mathrm{x}}},
   \end{equation*}
   where $C$ is a constant with $C \leq p_{\max} \frac{\pi^{d_{\mathrm{x}}/2}}{\Gamma(1+ d_{\mathrm{x}}/2)}r^{d_{\mathrm{x}}}_{K^{\mathrm{x}}}$.
   Since $C_{\mathcal{A}}  = p_{\max} \frac{\pi^{d_{\mathrm{x}}/2}}{\Gamma(1+ d_{\mathrm{x}}/2)}r^{d_{\mathrm{x}}}_{K^{\mathrm{x}}} +1$, Bernstein's inequality yields
   \begin{equation*}
       \mathbb{P}(N_x \geq C_{\mathcal{A}} nh_{\mathrm{x}}^{d_{\mathrm{x}}})\le \mathbb{P}\Big(\sum_{i = 1}^n \xi_i \geq (C_{\mathcal{A}} -C)nh_{\mathrm{x}}^{d_{\mathrm{x}}}\Big)\leq \exp\Big(- \frac{(C_{\mathcal{A}}-C)^2}{\frac{4}{3}C + \frac{2}{3} C_{\mathcal{A}}} nh_{\mathrm{x}}^{d_{\mathrm{x}}}\Big)\leq\exp\Big(- \frac{1}{2 C_{\mathcal{A}}} nh_{\mathrm{x}}^{d_{\mathrm{x}}}\Big) . 
   \end{equation*}
\end{proof}
\begin{proof}[Proof of \Cref{thm:weights_Lemma}]
\emph{(i)} The fact that $B_{nx}$ is invertible follows from the fact that $\lambda_{\min}(B_{nx})>0$.
    
\emph{(ii)}By construction, $B_{nx}$ is a symmetric matrix. First, we rewrite
    \begin{align*}
        \sum_{i = 1}^n |w_i^{(\ell)} (x)|^2 & = \sum_{i = 1}^n e_1^{\top} B_{nx}^{-1}K^{\mathrm{x}}(\frac{X_i-x}{h})^2V(\frac{X_i-x}{h})V^{\top}(\frac{X_i-x}{h})B_{nx}^{-1}e_1\\
        & = e_1^{\top} B_{nx}^{-1} \Big(\sum_{i = 1}^n  K^{\mathrm{x}}(\frac{X_i-x}{h})^2 V(\frac{X_i-x}{h})V^{\top}(\frac{X_i-x}{h})\Big) B_{nx}^{-1}e_1\\
        & \leq \|K^x\|_{\infty} e_1^{\top}B_{nx}^{-1} (\sum_{i = 1}^n  K^{\mathrm{x}}(\frac{X_i-x}{h}) V(\frac{X_i-x}{h})V^{\top}(\frac{X_i-x}{h})) B_{nx}^{-1}e_1\\
        & = \|K^x\|_{\infty} e_1^{\top}B_{nx}^{-1} B_{nx} B_{nx}^{-1}e_1\\
        & = \|K^x\|_{\infty} e_1^{\top}B_{nx}^{-1} e_1\\
        & \leq \frac{\|K^x\|_{\infty}}{\lambda_{\min}(B_{nx})}\\
        & \lesssim \frac{\|K^x\|_{\infty}}{nh^{d_{\mathrm{x}}}}.
    \end{align*}
    The first equality follows from $e^{\top}B_{nx}^{-1}V(\frac{X_i-x}{h})V^{\top}(\frac{X_i-x}{h})B_{nx}^{-1}e_1 = \|V^{\top}(\frac{X_i-x}{h})B_{nx}^{-1}e_1\|^2\geq 0$. Furthermore, we assumed that $K^{\mathrm{x}}(x)\geq 0$ for all $x \in \mathcal{X}$. 
    
\emph{(iii)}  The Cauchy-Schwarz-inequality and (ii) yields on $\mathcal{E}_{nx}$
    \begin{equation*}
        \sum_{i = 1}^n |w_i^{(\ell)} (x)| \leq \sqrt{N_{x}} \sqrt{\sum_{i = 1}^n |w_i^{(\ell)} (x)|^2}\lesssim \sqrt{N_x}\sqrt{\frac{\|K^x|_{\infty}}{nh^{d_{\mathrm{x}}}}}.
    \end{equation*}
   On the event $\mathcal{A}_{nx}$, we can conclude
   $\sum_{i=1}^n|w_i^{(\ell)}(x)| \lesssim 1.$
\end{proof}

\end{document}